\documentclass[11pt,a4paper]{article}
\usepackage[margin=26.8mm]{geometry}
\usepackage[T1]{fontenc}
\usepackage{lmodern}
\usepackage{amsmath,amssymb,amsthm,mathtools}
\usepackage{microtype}
\usepackage{graphicx}
\usepackage{tikz}
\usepackage[numbers,sort&compress]{natbib}
\usepackage{xurl}
\usepackage[hidelinks]{hyperref}

\theoremstyle{plain}
\newtheorem{theorem}{Theorem}[section]
\newtheorem{proposition}[theorem]{Proposition}
\newtheorem{lemma}[theorem]{Lemma}
\newtheorem{corollary}[theorem]{Corollary}
\theoremstyle{remark}
\newtheorem{remark}[theorem]{Remark}
\newcommand{\R}{\mathbb R}
\newcommand{\dd}{\,\mathrm d}
\newcommand{\supp}{\operatorname{supp}}
\newcommand{\curl}{\operatorname{curl}}
\newcommand{\diver}{\operatorname{div}}
\newcommand{\norm}[1]{\left\|#1\right\|}
\newcommand{\BS}{\mathcal B}
\newcommand{\HH}{\mathbb H}
\numberwithin{equation}{section}

\allowdisplaybreaks[2]

\hypersetup{pdftitle={Lebesgue norm inflation for the three-dimensional Euler and Navier--Stokes equations},pdfsubject={Velocity norm inflation, axisymmetric Euler and Navier--Stokes equations}}

\makeatletter
\let\preprint@maketitle\@maketitle
\renewcommand{\@maketitle}{%
  \ifx\@author\@empty
    \ifx\@date\@empty
      \newpage\null\vskip 2em
      \begin{center}
        {\LARGE\@title\par}
      \end{center}
      \par\vskip 1em
    \else
      \preprint@maketitle
    \fi
  \else
    \preprint@maketitle
  \fi
}
\makeatother

\begin{document}
\title{Lebesgue norm inflation for the three-dimensional Euler and Navier--Stokes equations}
\author{%
  Maotuo Guo\thanks{School of Science, Harbin University of Science and Technology, Harbin 150080, P. R. China. Email: 18813122370@163.com},%
  \quad
  Shiyang Xiong\thanks{School of Mathematical Sciences, Shanghai Jiao Tong University, Shanghai 200240,  P. R. China. \textbf{Corresponding author}. Email: XiongSY2026@sjtu.edu.cn},%
  \quad
  Chuankai Zhao\thanks{School of Mathematics, Statistics and Mechanics, Beijing University of Technology, Beijing 100124, P. R. China. Email: chuankaizhao@amss.ac.cn}%
}
\date{}
\maketitle

\begin{abstract}
We prove norm inflation of the velocity in $L^p(\R^3)$ for the incompressible Euler equations when $1<p<\infty$, $p\ne2$, and for the unforced Navier--Stokes equations when $1<p<3$, $p\ne2$. Our examples are global smooth axisymmetric flows without swirl arising from compactly supported initial velocities. For $2<p<3$, the Navier--Stokes result answers a question of Luo~\cite{Luo25} and holds even for arbitrarily small initial kinetic energy. For $1<p<2$, the initial kinetic energy must diverge along any sequence of classical Navier--Stokes solutions exhibiting norm inflation. The constructions rely on the radial expansion of a thin vortex ring for $p>2$ and the separation of two vortex rings of opposite circulation for $1<p<2$.
\end{abstract}

\section{Introduction}\label{sec:intro}

\subsection{Background and motivation}
We consider the Cauchy problem on $\R^3$ for the incompressible Euler equations
\begin{equation}\label{eq:euler}
 \begin{cases}
  \partial_tu+(u\cdot\nabla)u+\nabla\pi=0,\\
  \diver u=0,\\
  u(x,0)=u_0(x)
 \end{cases}
\end{equation}
and for the unforced Navier--Stokes equations with viscosity $\nu>0$
\begin{equation}\label{eq:fluid}
 \begin{cases}
  \partial_tu-\nu\Delta u+(u\cdot\nabla)u+\nabla\pi=0,\\
  \diver u=0,\\
  u(x,0)=u_0(x)
 \end{cases}
\end{equation}
Here $u$ is the velocity, $\pi$ is the pressure and $u(t)=u(\cdot,t)$. We are interested in how large $\norm{u(t)}_{L^p}$ can become in a short time if $\norm{u_0}_{L^p}$ is small. More precisely, we say that norm inflation occurs in $L^p(\R^3)$ if there exist smooth solutions $u_n$ and times $t_n\downarrow0$ such that
\[
 \norm{u_n(0)}_{L^p}\longrightarrow0,\qquad
 \norm{u_n(t_n)}_{L^p}\longrightarrow\infty.
\]

The energy identity excludes norm inflation in $L^2$ for both equations. Under the scaling
\[
 u_\lambda(x,t)=\lambda u(\lambda x,\lambda^2t),\qquad
 \norm{u_\lambda(t)}_{L^p}=\lambda^{1-3/p}\norm{u(\lambda^2t)}_{L^p}
\]
the space $L^p(\R^3)$ is supercritical for $p<3$, critical for $p=3$ and subcritical for $p>3$. For $p<3$, taking $\lambda$ large reduces the initial norm and shortens the observation time from $T$ to $T/\lambda^2$. The final norm acquires the same factor $\lambda^{1-3/p}$ as the initial norm. We must therefore find flows for which $\norm{u(T)}_{L^p}/\norm{u(0)}_{L^p}$ is arbitrarily large.

For the Navier--Stokes equations, Kato~\cite{Kato84} proved that sufficiently small $L^3$ data give rise to global solutions whose $L^3$ norm remains small. For $3<p<\infty$ the local $L^p$ theory gives a uniform time of existence and an $L^p$ bound for data in a bounded set~\cite{GM85}. Thus norm inflation is excluded for $3\le p<\infty$. Fujita and Kato~\cite{FK} established local well-posedness in the critical Sobolev space $\dot H^{1/2}(\R^3)$ and global well-posedness for sufficiently small initial data. Cannone~\cite{Cannone97} obtained global mild solutions for small initial data in the critical Besov spaces $\dot B_{q,\infty}^{-1+3/q}(\R^3)$, $3<q\le6$. Koch and Tataru~\cite{KT01} further established global well-posedness for small initial data in $\mathrm{BMO}^{-1}(\R^3)$. See also Tsai~\cite[Chapter~5]{Tsai18} for an introduction to the theory of mild solutions. In the supercritical range, Leray~\cite{Leray34} constructed global weak solutions for $L^2$ data and Calder\'on~\cite{Cal90} for $L^p$ data with $2<p<3$.

For the Euler equations the Cauchy problem is locally well posed in $H^s$ for $s>5/2$~\cite{KP88,MP94,MB02} and in certain critical Besov spaces~\cite{Vishik98,PP04,Zhou04}. Even for $s>5/2$, the solution map in $H^s$ is nowhere locally uniformly continuous~\cite{Inci15}. Bourgain and Li proved strong ill-posedness in borderline Sobolev and Besov spaces and in the integer $C^m$ spaces~\cite{BL15Sob,BL21,BL15Cm}. Cheskidov and Shvydkoy~\cite{CS10} constructed periodic initial data for which every weak solution of the Euler equations is discontinuous at $t=0$ in $B^{5/2}_{2,\infty}(\mathbb T^3)$. For the two-dimensional Euler equations, Elgindi and Jeong~\cite{EJ17} proved norm inflation of the vorticity in $H^1(\mathbb T^2)$, while Elgindi and Masmoudi~\cite{EM20} established norm inflation of the velocity in $C^1(\R^2)\cap L^2(\R^2)$. Misio{\l}ek and Yoneda~\cite{MY18} obtained weak norm inflation for the velocity in a family of Besov spaces $B^2_{r_j,q_j}(\R^2)$ with $r_j\to2$ and $q_j\to1$.

For Navier--Stokes, Bourgain and Pavlovi\'c~\cite{BP} showed that for every $\varepsilon>0$ there is a solution whose $\dot B^{-1}_{\infty,\infty}$ norm is at most $\varepsilon$ initially and exceeds $\varepsilon^{-1}$ at some time $0<t<\varepsilon$. The space $\dot B^{-1}_{\infty,\infty}$ is critical since its norm is invariant under $u_0(x)\mapsto\lambda u_0(\lambda x)$. This norm inflation implies that the solution map is discontinuous at the origin, establishing the ill-posedness of the Navier--Stokes equations in $\dot B^{-1}_{\infty,\infty}$. See also Yoneda~\cite{Yon10} and Wang~\cite{Wang15} for $\dot B^{-1}_{\infty,q}$ with finite $q$, and Cheskidov and Dai~\cite{CD14} for the generalized Navier--Stokes equations.

Norm inflation concerns the behavior of a sequence of solutions, each of which may remain smooth for all time. We discuss its relation to the finite-time blowup announced by Alp\"oge and Buckmaster~\cite{AB26NS} for the unforced Navier--Stokes equations in Remark~\ref{rem:blowup-comparison}.

In the supercritical Sobolev range, Luo~\cite{Luo24} constructed solutions with arbitrarily small initial $H^s$ norm and arbitrarily large $\dot H^s$ norm in a short time, for Euler when $0<s<5/2$ and for Navier--Stokes when $0<s<1/2$. Luo~\cite{Luo25} subsequently constructed Navier--Stokes solutions with arbitrarily small initial $\dot B^s_{p,1}$ norm and arbitrarily large final $\dot B^s_{p,\infty}$ norm whenever
\[
 1\le p\le\infty,\qquad -3<s-3/p<-1,\qquad s\ne0.
\]
In Luo's reduced equations, mixing of the swirl component increases norms of positive order, while unmixing increases norms of negative order. At order zero, either rearrangement preserves the $L^p$ norm of a passively transported scalar. Indeed, $\norm{f\circ\Phi_t^{-1}}_{L^p}=\norm{f}_{L^p}$ for every volume-preserving flow $\Phi_t$.

Luo~\cite{Luo25} asked whether the Navier--Stokes velocity can exhibit norm inflation in $L^p(\R^3)$ for $2<p<3$.

When $2<p<3$ and the energy is small, large velocities on sets of small measure must account for the growth. Indeed, at any time $t$ and for any $A>0$,
\[
 \int_{\{|u|\le A\}} |u|^p\dd x\le A^{p-2}\norm{u_0}_{L^2}^2,\qquad
 \big|\{|u|>A\}\big|\le A^{-2}\norm{u_0}_{L^2}^2.
\]

To produce such velocities we use axisymmetric Euler flows without swirl. In these flows the quantity transported along particle paths is $\omega^\theta/r$, where $\omega^\theta$ is the azimuthal vorticity and $r$ is the distance to the axis. Thus, along each particle path $Y(t)=(r(t),z(t))$ off the axis,
\[
 \omega^\theta(Y(t),t)=\frac{r(t)}{r(0)}\,\omega^\theta(Y(0),0).
\]
We exploit the increase in $|\omega^\theta|$ as a thin vortex ring moves away from the axis. For $1<p<2$ we use two rings whose velocities nearly cancel at first. As the rings move apart, the cancellation is lost.

\subsection{Main results}
Conservation of energy precludes norm inflation in $L^2$. Our first theorem shows that for Euler this is the only exception among the spaces $L^p(\R^3)$ with $1<p<\infty$.

\begin{theorem}\label{thm:euler}
Let $1<p<\infty$, $p\ne2$. For every $\varepsilon,\tau,M>0$, there exist a divergence-free axisymmetric velocity without swirl $u_0\in C_c^\infty(\R^3;\R^3)$ and a time $0<t_*<\tau$ such that its global smooth solution of the three-dimensional incompressible Euler equations~\eqref{eq:euler} satisfies
\[
 \norm{u_0}_{L^p(\R^3)}<\varepsilon,
 \qquad \norm{u(\cdot,t_*)}_{L^p(\R^3)}>M.
\]
The solution belongs to $C([0,T];H^m(\R^3))$ for every finite $T$ and every nonnegative integer $m$.
\end{theorem}

For the Navier--Stokes equations we obtain norm inflation in the two supercritical ranges $1<p<2$ and $2<p<3$. The latter case answers Luo's question~\cite{Luo25}.

\begin{theorem}\label{thm:ns}
Let $1<p<3$, $p\ne2$. For every $\varepsilon,\tau,M>0$, there exist a divergence-free axisymmetric velocity without swirl $u_0\in C_c^\infty(\R^3;\R^3)$ and a time $0<t_*<\tau$ such that its unique global smooth solution of the three-dimensional incompressible Navier--Stokes equations~\eqref{eq:fluid} with $\nu=1$ satisfies
\[
 \norm{u_0}_{L^p(\R^3)}<\varepsilon,
 \qquad \norm{u(\cdot,t_*)}_{L^p(\R^3)}>M.
\]
The solution belongs to $C([0,T];H^m(\R^3))$ for every finite $T$ and every nonnegative integer $m$ and has no swirl.
\end{theorem}

For $2<p<3$, Chen and Xie~\cite{ChenXie26} also proved norm inflation for Navier--Stokes.

\begin{remark}
For $2<p<3$, Corollary~\ref{cor:small-energy-inflation} shows that the data in Theorem~\ref{thm:ns} can be chosen so that
\[
 \norm{u_0}_{L^p}+\norm{u_0}_{L^2}<\varepsilon,\qquad
 \sup_{t\ge0}\norm{u(t)}_{L^2}<\varepsilon.
\]
For $1<p<2$ we have the following estimate without any symmetry assumption (Proposition~\ref{prop:energy-lowp}). Every classical solution $u\in C([0,T];H^3(\R^3))$ of~\eqref{eq:fluid} with $\nu=1$ and $u_0\in L^p(\R^3)$ satisfies
\[
 \norm{u(t)}_{L^p}\le\norm{u_0}_{L^p}
        +C_p t^{1/p-1/2}\norm{u_0}_{L^2}^{2/p}.
\]
Hence any sequence of these solutions exhibiting norm inflation satisfies $\norm{u_n(0)}_{L^2}\to\infty$.

In both ranges of $p$, the observation times in Theorem~\ref{thm:ns} vary with the data. For any $T>0$, the solutions in that theorem rule out continuity at zero of the solution map from the $L^p$ topology into $C([0,T];L^p)$ (Remark~\ref{rem:energy-distinction}).
\end{remark}

\begin{remark}
The ranges are sharp for $1<p<\infty$. The energy identity excludes $p=2$ for both equations, and the bounds recalled above exclude $3\le p<\infty$ for Navier--Stokes.
\end{remark}

\begin{remark}\label{rem:blowup-comparison}
Under the profile hypotheses of Theorem~1.1 of Alp\"oge and Buckmaster~\cite{AB26NS}, the velocity remains bounded in $L^p$ up to the blowup time for every $1<p<3$.\footnote{For $1<p\le2$ use Proposition~\ref{prop:energy-lowp} and the energy bound. For $2<p<3$, normalize the singular time to one. Interpolation between $L^2$ and $L^6$ and the bound $\norm{\nabla u(t)}_2\le C(1-t)^{-1/4}$ give $\norm{u(t)}_{2p}^2\le C(1-t)^{-3(p-1)/(4p)}$. The Duhamel integral in $L^p$ is bounded by $C\int_0^t(t-s)^{-1/2}(1-s)^{-3(p-1)/(4p)}\dd s$, uniformly for $t<1$ since $3(p-1)/(4p)<1/2$.}
\end{remark}

\subsection{Strategy of the proof}
\begingroup
\setlength{\abovedisplayskip}{5pt}
\setlength{\belowdisplayskip}{5pt}
\setlength{\intextsep}{7pt}
The main step in the proof of both theorems is to construct, for any given $\Lambda>1$, a smooth Euler solution $u$ and a time $T>0$ such that
\[
 \norm{u(T)}_{L^p}>\Lambda\norm{u(0)}_{L^p}>0.
\]
Once this is done, a cutoff argument and scaling give Theorem~\ref{thm:euler}. For Theorem~\ref{thm:ns} we also use the vanishing viscosity limit to carry the same inequality over to Navier--Stokes solutions.

\subsubsection{Radial expansion for \texorpdfstring{$p>2$}{p > 2}}\label{intro:expansion}\label{intro:model}
We first use a circular core model to explain why radial expansion can amplify the velocity norm when $p>2$. Consider a thin vortex ring of radius $R$, core radius $a\ll R$ and circulation of magnitude $\Gamma$. As the ring expands, its cross section shrinks by incompressibility. Since the circulation is conserved, the speed near the core increases. For $p>2$, this region gives the dominant contribution to the $L^p$ norm of the velocity.

Suppose for the moment that the cross section remains circular with a fixed rescaled vorticity profile. The speed near the core is then of order $\Gamma/a(t)$, so we expect
\[
 \norm{u(t)}_{L^p}\simeq
 \frac{\Gamma}{a(t)}\bigl(R(t)a(t)^2\bigr)^{1/p}.
\]
Since $R(t)a(t)^2$ is conserved, the predicted amplification is
\[
 \frac{\norm{u(T)}_{L^p}}{\norm{u(0)}_{L^p}}
 \simeq\frac{a(0)}{a(T)}
 =\left(\frac{R(T)}{R(0)}\right)^{1/2}.
\]

The difficulty is that the cross section may stretch into a long thin filament during the expansion. A small cross-sectional area alone does not ensure that the circulation is concentrated in a small disk. For $2<p<3$, Chen and Xie~\cite{ChenXie26} obtained this concentration for a fixed fraction of the circulation by estimating the logarithmic energy of the core.

We need such concentration only at the final time, when we seek a lower bound for the velocity norm. At time zero, the planar Biot--Savart estimate gives an upper bound in terms of the circulation and the maximum vorticity of the core, regardless of its shape. We therefore prescribe a circular core at the final time and solve the Euler equations backwards.

To produce the radial expansion, we use a pair of background rings with opposite circulations, symmetric about the plane $z=0$ (Figure~\ref{fig:motion}). By the theorem of Choi and Jeong~\cite{CJAnti}, the outer radius $R_*(t)$ of the background vorticity support tends to infinity as $t\to\infty$.

\begin{figure}[!htbp]
\centering
\begingroup
\definecolor{ink}{HTML}{1C2D40}
\definecolor{axisgray}{HTML}{586B78}
\definecolor{guidegray}{HTML}{8A9AA6}
\definecolor{negv}{HTML}{13557F}
\definecolor{posv}{HTML}{A14320}
\setlength{\fboxsep}{2pt}\setlength{\fboxrule}{0pt}%
\resizebox{.99\linewidth}{!}{\fbox{%
\begin{tikzpicture}[x=1pt,y=1pt,font=\fontsize{10.7}{12}\selectfont,>=stealth,
 color=ink,inner sep=1.1pt,line join=round,line cap=round,
 coord/.style={->,line width=.56pt,axisgray},
 guide/.style={guidegray,dash pattern=on 2pt off 2pt,line width=.45pt},
 upper/.style={draw=negv,line width=.95pt,fill=negv!24!white},
 lower/.style={draw=posv,line width=.95pt,fill=posv!24!white}]
\path[use as bounding box] (-18,-59) rectangle (447,75);
\foreach \dx/\tm in {0/0,151/{t_1},302/{t_2}} {
 \begin{scope}[shift={(\dx,0)}]
  \draw[coord] (0,-55)--(0,56) node[above] {$z$};
  \draw[coord] (-3,0)--(136,0) node[right] {$r$};
  \node at (66,68) {$t=\tm$};
 \end{scope}
}
\draw[guide] (0,40)--(60,40)--(60,-40)--(0,-40);
\node[left] at (-2,40) {$1$};
\node[left] at (-2,-40) {$-1$};
\node[fill=white] at (60,-8) {$3/2$};
\draw[axisgray] (60,-2)--(60,2);
\node[right,negv] at (75,40) {$\bar\omega_0\le 0$};
\node[right,posv] at (75,-40) {$\bar\omega_0\ge 0$};
\foreach \sy/\sty/\col in {1/upper/negv,-1/lower/posv} {
 \begin{scope}[yscale=\sy]
  \draw[\sty] (60,40) circle[radius=9.3pt];
  \begin{scope}[shift={(151,0)}]
   \draw[\col,->,line width=.95pt] (60,40) .. controls (61,36) and (63.8,31.8).. (67.1,29.4);
   \draw[\sty,rotate around={-16:(75,20)}] (75,20) ellipse[x radius=9.32pt,y radius=7.42pt];
  \end{scope}
  \begin{scope}[shift={(302,0)}]
   \draw[\col,->,line width=.95pt] (60,40) .. controls (64,18) and (86,12.7).. (104.5,9.5);
   \draw[\sty] (107,9.5) .. controls (107,12.7) and (111.8,14.9)..(117.5,13.5)
     .. controls (123,12.4) and (126,10.6)..(126,7.7)
     .. controls (126,5.3) and (121.5,3.6)..(115,4.1)
     .. controls (110,4.5) and (107,6.9)..(107,9.5) -- cycle;
  \end{scope}
 \end{scope}
}
\begin{scope}[shift={(302,0)}]
 \draw[guide] (126,7.7)--(126,-52);
 \draw[<->,axisgray,line width=.56pt] (0,-51)--(126,-51)
 node[pos=.53,fill=white,inner xsep=4pt,text=ink] {$R_*(t_2)$};
\end{scope}
\end{tikzpicture}%
}}%
\endgroup
\caption{Meridional sections of the background rings at times $0$, $t_1$ and $t_2$, with $0<t_1<t_2$. The arrows are schematic. The argument uses only the growth of the outer radius $R_*(t)$ of the vorticity support. The thin ring is omitted.}
\label{fig:motion}
\end{figure}
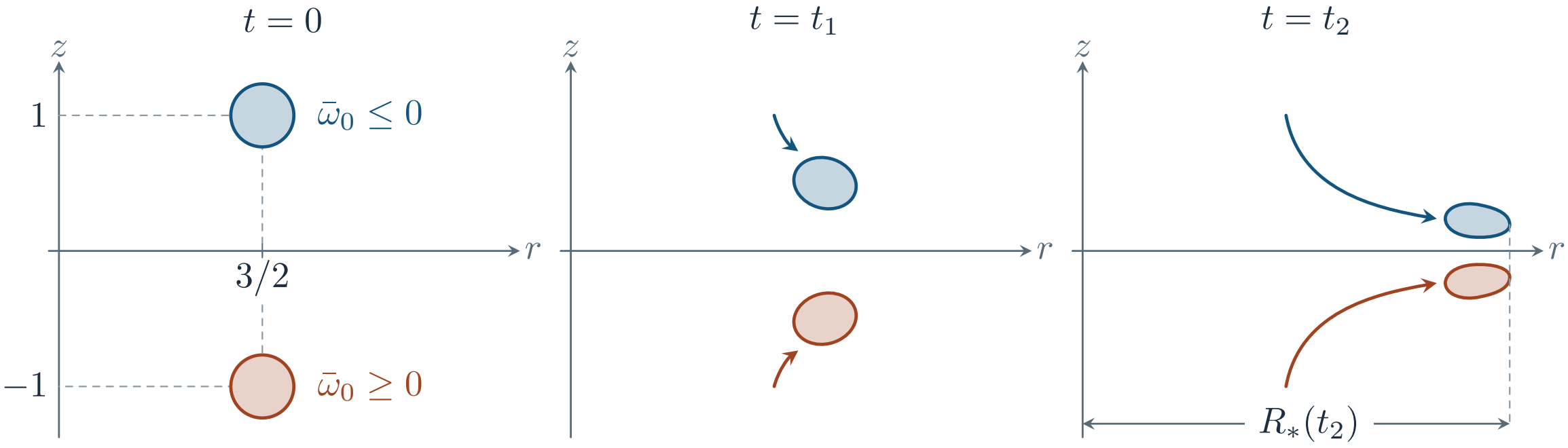
\endgroup
\newpage

Thus, given $G_*>1$, we can find a time $T$ and a trajectory $X(t)=(R(t),Z(t))$ of the background flow with $G:=R(T)/R(0)>G_*$. The trajectory stays a positive distance from both the axis and the background vorticity support on $[0,T]$ (Lemma~\ref{lem:background}).

With $X$ and $T$ fixed, we place a thin vortex ring at time $T$ with its cross section centred at $X(T)$. We take a fixed smooth radial profile $\rho$, core radius $\delta$ and circulation of magnitude
\[
 \Gamma=\delta^{\frac12(1-\frac2p)}.
\]
As $\delta\to0$, the influence of the ring on the background flow vanishes with $\Gamma$, whereas its contribution to the final velocity norm grows like $\Gamma\delta^{2/p-1}\to\infty$.

Applying Lemma~\ref{lem:coupling} backwards in time, we find that the core remains close to the reference trajectory $X(t)$. Let $f_\delta$ denote the magnitude of the angular vorticity of the core. Since $f_\delta/r$ is transported by the full Euler flow $u_\delta$, we obtain
\[
 \norm{f_\delta(0)}_{L^\infty}
 \le \frac{1+o(1)}{G}\norm{f_\delta(T)}_{L^\infty}.
\]
Combining the Biot--Savart estimate at time zero with Stokes' theorem at time $T$, we recover the amplification predicted by the circular model (Proposition~\ref{prop:high}),
\[
 \liminf_{\delta\to0}
 \frac{\norm{u_\delta(T)}_{L^p}}{\norm{u_\delta(0)}_{L^p}}
 \ge c_{p,\rho}G^{1/2},
\]
where $c_{p,\rho}>0$ is independent of $G$ and $T$. We can thus make the ratio arbitrarily large by choosing first $G$ sufficiently large and then $\delta$ sufficiently small.

\subsubsection{Cancellation for \texorpdfstring{$1<p<2$}{1 < p < 2}}
For $1<p<2$ we make the initial velocity small by choosing two concentric rings of equal and opposite circulations and nearly equal radii. Their velocity fields nearly cancel at time zero. As the rings move in opposite directions along the symmetry axis, this cancellation is lost (Figure~\ref{fig:separation}).

\begingroup
\setlength{\intextsep}{7pt plus 1pt minus 1pt}
\setlength{\abovecaptionskip}{3pt}
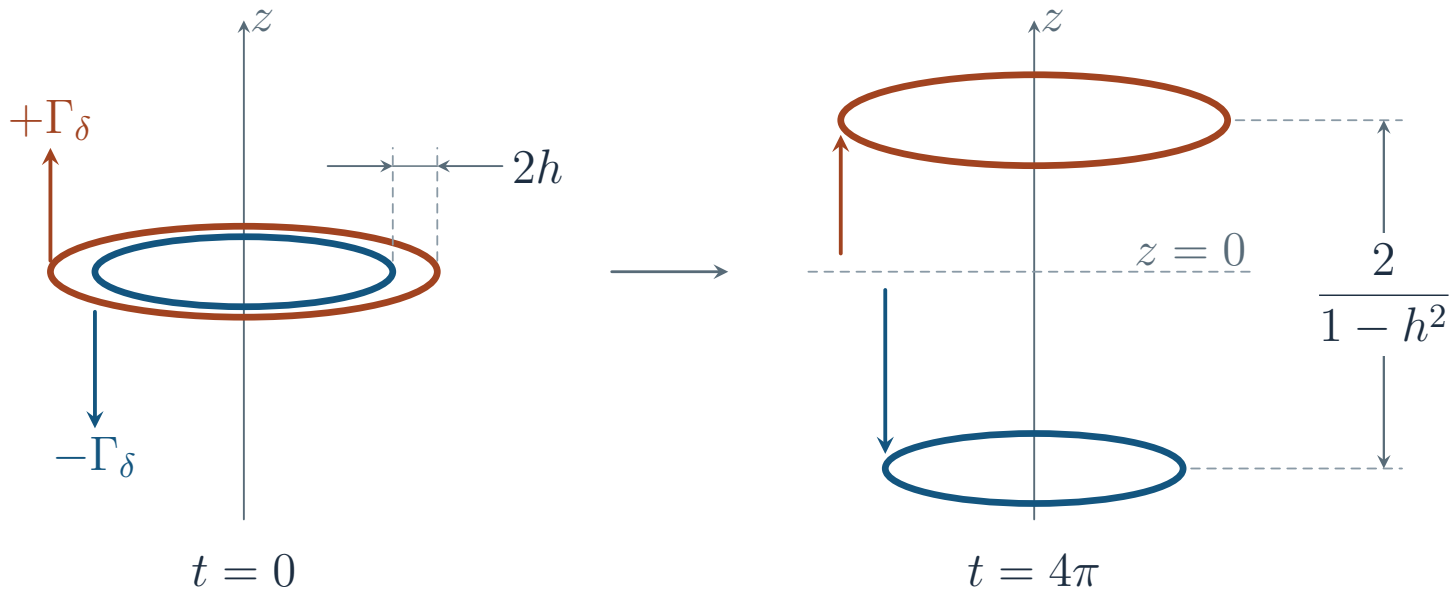
\begin{figure}[!htbp]
\centering
\begingroup
\definecolor{ink}{HTML}{1C2D40}
\definecolor{axisgray}{HTML}{586B78}
\definecolor{guidegray}{HTML}{8A9AA6}
\definecolor{negv}{HTML}{13557F}
\definecolor{posv}{HTML}{A14320}
\def\scaleR{47}
\def\hh{.13}
\pgfmathsetmacro{\Rp}{\scaleR*(1+\hh)}
\pgfmathsetmacro{\Rm}{\scaleR*(1-\hh)}
\pgfmathsetmacro{\Zp}{\scaleR/(1+\hh)}
\pgfmathsetmacro{\Zm}{-\scaleR/(1-\hh)}
\newcommand{\vortex}[3]{
 \draw[#1,line width=1.85pt] (0,#3) ellipse [x radius=#2 pt,y radius=.235*#2 pt];}
\newcommand{\zaxis}{
 \draw[axis] (0,-68)--(0,69) node[right,pos=1] {$z$};}
\setlength{\fboxsep}{3pt}\setlength{\fboxrule}{0pt}%
\resizebox{.67\linewidth}{!}{\fbox{%
\begin{tikzpicture}[x=1pt,y=1pt,>=stealth,font=\fontsize{13.3}{15}\selectfont,
 text=ink,inner sep=1.5pt,line join=round,line cap=round,
 axis/.style={axisgray,line width=.52pt,->},
 guide/.style={guidegray,dash pattern=on 2.4pt off 2pt,line width=.5pt},
 mov/.style={line width=1.05pt,->},
 bar/.style={<->,line width=.62pt,axisgray}]

\path[use as bounding box](-85,-89) rectangle (344,74);
\begin{scope}
\zaxis
\vortex{posv}{\Rp}{0}
\vortex{negv}{\Rm}{0}
\draw[posv,mov] (-\Rp,3) --(-\Rp,34) node[above,text=posv] {$+\Gamma_\delta$};
\draw[negv,mov] (-\Rm,-11) --(-\Rm,-43) node[below,text=negv] {$-\Gamma_\delta$};
\draw[guide] (\Rm,3)--(\Rm,34);
\draw[guide] (\Rp,3)--(\Rp,34);
\draw[axis] (23,29)--(\Rm,29);
\draw[axis] (71,29)--(\Rp,29);
\node[right] at (72,29){$2h$};
\draw[axisgray,thin] (\Rm,29)--(\Rp,29);
\node at (0,-82){$t=0$};
\end{scope}
\draw[line width=.77pt,axisgray,->] (101,0)--(133,0);
\begin{scope}[shift={(217,0)}]
\zaxis
\draw[guide] (-62,0) --(60,0) node[above left,text=axisgray] {$z=0$};
\vortex{posv}{\Rp}{\Zp}
\vortex{negv}{\Rm}{\Zm}
\draw[guide] ({\Rp+2.2},\Zp)--(101,\Zp);
\draw[guide] ({\Rm+2.2},\Zm)--(101,\Zm);
\draw[bar] (96,\Zm)--(96,\Zp) node[pos=.5,text=ink,fill=white,inner sep=3pt] {$\displaystyle\frac{2}{1-h^2}$};
\draw[posv,mov] (-\Rp,5)--(-\Rp,{\Zp-4});
\draw[negv,mov] (-\Rm,-5)--(-\Rm,{\Zm+4});
\node at (0,-82){$t=4\pi$};
\end{scope}
\end{tikzpicture}%
}}%
\endgroup
\caption{Axial separation of the two limiting vortex filaments of opposite circulation.}
\label{fig:separation}
\end{figure}
\endgroup

Take two rings in the plane $z=0$ with radii $R_\pm=1\pm h$, core radius $\delta\ll h$ and circulations $\pm\Gamma_\delta=\pm|\log\delta|^{-1}$. By Butt\`a, Cavallaro and Marchioro~\cite{BCM} (Lemma~\ref{lem:ring-concentration}, see also~\cite{BCM00,BM20}), for fixed $h$ and $t$ the normalized vorticities concentrate as $\delta\to0$ at \mbox{$X_\pm(t)=(R_\pm,\pm t/(4\pi R_\pm))$}. At $T=4\pi$ the axial separation of the limiting circles is $2/(1-h^2)$, which tends to $2$ as $h\to0$.

For $1<p<2$ the velocity induced by a circular filament belongs to $L^p(\R^3)$ and depends continuously on its radius and height. By~\eqref{eq:twoconv}, the Euler velocity $u_{\delta,h}$ therefore satisfies
\[
 \lim_{h\to0}\lim_{\delta\to0}
 \frac{\norm{u_{\delta,h}(t)}_{L^p}}{\Gamma_\delta}
 =\begin{cases}
 0,&t=0,\\
 c_p>0,&t=4\pi.
 \end{cases}
\]
Taking first $h$ and then $\delta$ small makes $\norm{u_{\delta,h}(4\pi)}_{L^p}/\norm{u_{\delta,h}(0)}_{L^p}$ arbitrarily large.

\subsubsection{From Euler to Navier--Stokes}
\enlargethispage{-5.5\baselineskip}
We now explain how to pass from an arbitrarily large amplification ratio for Euler to norm inflation for both equations. Both constructions give compactly supported initial vorticity. To obtain compactly supported initial velocity, we cut off a vector potential of the initial velocity and take the curl. For a sufficiently large cutoff radius, the resulting Euler solution still satisfies
\[
 \norm{u(T)}_{L^p}>\Lambda\norm{u(0)}_{L^p}>0.
\]
Euler scaling then allows us to prescribe the initial norm and the observation time independently.

Let $v^\nu$ be the Navier--Stokes solution with viscosity $\nu$ and the same initial data. By Lemma~\ref{lem:viscous-lp}, for all sufficiently small $\nu$ we have
\[
 \sup_{0\leq t\leq T}\norm{v^\nu(t)-u(t)}_{L^p}\leq C_{u,T,p}\nu.
\]
Hence $\norm{v^\nu(T)}_{L^p}>\Lambda\norm{v^\nu(0)}_{L^p}$ for small $\nu$. Since $p<3$, we can rescale $v^\nu$ to unit viscosity and a prescribed initial $L^p$ norm while the observation time tends to zero as $\nu\to0$. This rescaling leaves the amplification ratio unchanged.

Section~\ref{sec:prelim} collects the preliminary results on axisymmetric flows. We construct the Euler solutions for $p>2$ in Section~\ref{sec:above} and for $1<p<2$ in Section~\ref{sec:low}. In Section~\ref{sec:completion} we complete the proofs of both theorems and establish the assertions concerning the initial kinetic energy.\enlargethispage{2.5\baselineskip}

\section{Preliminaries}\label{sec:prelim}
In this section we collect the preliminary results needed for the two constructions. We first recall the equations for axisymmetric Euler flows without swirl. We then state two results on vortex motion, one used to construct the background flow in Section~\ref{sec:above} and the other to describe the separation of two thin rings in Section~\ref{sec:low}. Finally, to estimate the velocity field, we decompose the Biot--Savart kernel in the meridional plane.

\subsection{Axisymmetric Euler flows without swirl}
We recall two properties of axisymmetric Euler flows without swirl that we shall use repeatedly. Each vortex ring preserves its circulation, and the ratio of the azimuthal vorticity to the distance from the axis is constant along particle paths.

Let $u$ be a smooth solution of the Euler equations~\eqref{eq:euler}. We take the $x_3$-axis as the axis of symmetry and write
\[
 x=(r\cos\theta,r\sin\theta,z),\qquad
 r=(x_1^2+x_2^2)^{1/2},\qquad z=x_3.
\]
For $r>0$ the unit vectors in the radial, azimuthal and axial directions are
\[
 e_r=(\cos\theta,\sin\theta,0),\qquad
 e_\theta=(-\sin\theta,\cos\theta,0),\qquad
 e_z=(0,0,1).
\]
The flow is axisymmetric if the components of $u$ in this frame are independent of $\theta$. It is said to be without swirl if, in addition, $u^\theta=0$. In this case
\[
 u(x,t)=u^r(r,z,t)e_r+u^z(r,z,t)e_z.
\]
Each particle off the axis keeps its angular coordinate. We can therefore follow its motion in the meridional half-plane
\[
 \HH=\{Y=(r,z)\mid r>0,\ z\in\R\}.
\]
We also write $u(Y,t)=(u^r,u^z)(Y,t)$ for the meridional velocity. The volume element is $\dd x=r\dd\theta\dd Y$, where $\dd Y=\dd r\dd z$. Thus
\begin{equation}\label{eq:cylindrical-norm}
 \norm{u(\cdot,t)}_{L^p(\R^3)}^p
 =2\pi\int_\HH |(u^r,u^z)(Y,t)|^p r\dd Y,
 \qquad 1\le p<\infty.
\end{equation}

Write $\nabla_Y=(\partial_r,\partial_z)$ and $D_t=\partial_t+u^r\partial_r+u^z\partial_z$. Since $e_r$ and $e_z$ are constant along particle paths, the momentum equations reduce to
\[
 D_tu^r=-\partial_r\pi,\qquad D_tu^z=-\partial_z\pi.
\]
Incompressibility takes the form
\[
 \partial_r(ru^r)+\partial_z(ru^z)=0,
 \qquad\text{or equivalently}\qquad
 \diver_Y u=\partial_ru^r+\partial_zu^z=-\frac{u^r}{r}.
\]
The vorticity has only an azimuthal component,
\[
 \boldsymbol{\omega}=\curl u=\omega e_\theta,\qquad
 \omega=\omega^\theta=\partial_z u^r-\partial_r u^z.
\]
Taking $\partial_z$ of the radial equation and subtracting $\partial_r$ of the axial equation, we obtain
\[
 D_t\omega=-(\partial_ru^r+\partial_zu^z)\omega
            =\frac{u^r}{r}\omega.
\]
In the three-dimensional vorticity equation the same stretching term comes from $\partial_\theta e_r=e_\theta$. Indeed,
\[
 \partial_t\boldsymbol{\omega}+(u\cdot\nabla)\boldsymbol{\omega}
 =(\boldsymbol{\omega}\cdot\nabla)u
 =\frac{\omega}{r}\partial_\theta u
 =\frac{u^r}{r}\omega e_\theta.
\]
Since $\diver_Y u=-u^r/r$ and $D_t r=u^r$, the vorticity equation can be written in either of the following forms,
\begin{equation}\label{eq:transport}
 \partial_t\omega+\diver_Y(u\omega)=0,
 \qquad
 D_t\!\left(\frac{\omega}{r}\right)=0.
\end{equation}

For compactly supported vorticity, integration of the first identity over $\HH$ gives conservation of the meridional circulation,
\[
 \Gamma=\int_\HH\omega(Y,t)\dd Y
       =\int_\HH\omega(Y,0)\dd Y,
\]
since $u^r=0$ on the axis. The circulation is the vorticity flux through a single cross section, with area element $\dd Y$. The factor $2\pi r$ in~\eqref{eq:cylindrical-norm} comes from rotating this cross section about the axis.

The second identity describes how the vorticity of a particle changes with its distance from the axis. Along a trajectory $Y(t)=(r(t),z(t))$ with $\dot Y(t)=u(Y(t),t)$ and $r(0)>0$,
\[
 \omega(Y(t),t)=\frac{r(t)}{r(0)}\,\omega(Y(0),0).
\]
If we split the initial vorticity into several parts, each part evolves by~\eqref{eq:transport} with the same full velocity $u$. Thus each ring preserves its circulation and the sign of its vorticity.

The Biot--Savart law recovers a divergence-free velocity of finite energy from its vorticity. Writing $\BS=\curl(-\Delta)^{-1}$, we have for smooth compactly supported $\boldsymbol{\omega}$
\[
 u(x)=\BS\boldsymbol{\omega}(x)
 =\frac1{4\pi}\int_{\R^3}
   \frac{\boldsymbol{\omega}(y)\times(x-y)}{|x-y|^3}\dd y.
\]
The leading term in the far field vanishes. Indeed, since $\diver\boldsymbol{\omega}=0$, for $i=1,2,3$ we have
\[
 \int_{\R^3}\omega_i(x)\dd x
 =\int_{\R^3}\diver_x\bigl(x_i\boldsymbol{\omega}(x)\bigr)\dd x=0,
 \qquad \boldsymbol{\omega}=(\omega_1,\omega_2,\omega_3).
\]
The kernel of $\BS$ is $K^{(3)}(x)\xi=(4\pi)^{-1}\xi\times x/|x|^3$. Suppose $\supp\boldsymbol{\omega}\subset B(0,R)$ and $|x|>2R$. For any integer $m\ge0$ the zero mean allows us to subtract $\nabla^m K^{(3)}(x)$ from $\nabla^m K^{(3)}(x-y)$ in the convolution. Since $|x-sy|\ge |x|/2$ for $0\le s\le1$ and $y\in B(0,R)$, the mean value theorem gives
\begin{equation}\label{eq:farfield}
 |\nabla^m\BS\boldsymbol{\omega}(x)|
 \le C_m|x|^{-3-m}\int_{\R^3}|y||\boldsymbol{\omega}(y)|\dd y.
\end{equation}
Together with local smoothness, this decay gives $\BS\boldsymbol{\omega}\in H^m(\R^3)\cap W^{m,p}(\R^3)$ for every integer $m\ge0$ and $1<p<\infty$. For smooth flows on a finite time interval, uniform bounds on the vorticity support and the vorticity derivatives give continuity in these spaces by dominated convergence.

Here and below $H^m=W^{m,2}$ on $\R^3$. We write $L^{p,q}$ for the Lorentz space and $B^s_{p,q}$ and $\dot B^s_{p,q}$ for the inhomogeneous and homogeneous Besov spaces, respectively~\cite{BCD11}.

To ensure that the smooth data chosen in Sections~\ref{sec:above} and~\ref{sec:low} generate global Euler flows, we use the following theorem of Abidi, Hmidi and Keraani~\cite{AHK}.

\begin{lemma}[\cite{AHK}]\label{lem:global-axisymmetric}
Let $u_0\in B^{5/2}_{2,1}(\R^3)$ be divergence free and axisymmetric without swirl. Write $\curl u_0=\omega_0e_\theta$ and assume that $\omega_0/r\in L^{3,1}(\R^3)$. Then the Euler equations \eqref{eq:euler} have a unique global solution
\[
 u\in C([0,\infty);B^{5/2}_{2,1}(\R^3)),
 \qquad u(\cdot,0)=u_0,
\]
which remains axisymmetric without swirl. For every $t\ge0$,
\begin{equation}\label{eq:ur-r}
 \left\|\frac{u^r(\cdot,t)}r\right\|_{L^{\infty}(\R^3)}
 \le C\left\|\frac{\omega_0}r\right\|_{L^{3,1}(\R^3)},
\end{equation}
where $C$ is independent of $t$ and $u_0$.
\end{lemma}

For the finite-energy data used here, $\omega_0e_\theta$ is smooth and compactly supported. It vanishes on the axis, so $|\omega_0|=O(r)$ there and $\omega_0/r\in L^{3,1}(\R^3)$. By~\eqref{eq:farfield} and local smoothness, $u_0\in H^m(\R^3)$ for every integer $m\ge0$. Since
\[
 H^3(\R^3)\hookrightarrow B^{5/2}_{2,1}(\R^3)\hookrightarrow W^{1,\infty}(\R^3),
\]
Lemma~\ref{lem:global-axisymmetric} gives a uniform Lipschitz bound on each finite time interval $[0,T]$. The Sobolev continuation estimate then yields $u\in C([0,T];H^m(\R^3))$ for every integer $m\ge0$.

\subsection{Radial growth and axial motion of vortex rings}
The two constructions require different information about vortex motion. For $p>2$ we need a background flow whose vorticity reaches arbitrarily large radii. We shall use the following result of Choi and Jeong~\cite{CJAnti}.

\begin{lemma}[\cite{CJAnti}]\label{lem:radial-growth}
Let $u_0=\BS(\omega_0e_\theta)$, where $\omega_0e_\theta\in C_c^\infty(\R^3;\R^3)$ is axisymmetric. Assume that $\omega_0,\omega_0/r\in L^1(\R^3)\cap L^\infty(\R^3)$ and
\[
 \omega_0(r,-z)=-\omega_0(r,z),\qquad
 \omega_0(r,z)\le0\quad\text{for }z>0.
\]
Suppose also that
\[
 \begin{aligned}
  0&<\int_{(0,\infty)^2}-z\omega_0(r,z)\dd r\dd z<\infty,\\
  0&<\int_{(0,\infty)^2}-r^2\omega_0(r,z)\dd r\dd z<\infty.
 \end{aligned}
\]
Let $u$ be the corresponding global smooth Euler solution, with $\curl u=\omega e_\theta$. For each $\varepsilon>0$, there is $c_\varepsilon>0$, depending only on $\omega_0$ and $\varepsilon$, such that
\[
 \sup\{r\mid(r,z)\in\supp\omega(\cdot,t)\}
 \ge c_\varepsilon(1+t)^{1/15-\varepsilon}
 \qquad\text{for all }t\ge0.
\]
\end{lemma}

We shall use only that the outer radius tends to infinity, which follows by taking $0<\varepsilon<1/15$.

For $1<p<2$ we use two rings with opposite circulations. The concentration theorem of Butt\`a, Cavallaro and Marchioro~\cite{BCM} describes their axial motion when the initial radii are distinct and the circulations are of order $|\log\delta|^{-1}$.

\begin{lemma}[\cite{BCM}]\label{lem:ring-concentration}
Fix $N\ge1$, points $(r_i,z_i)\in\HH$, nonzero real numbers $a_i$, and constants $D,M>0$ such that
\[
 \min_{1\le i\le N}r_i>2D,
 \qquad |r_i-r_j|\ge2D\quad(i\ne j).
\]
For sufficiently small $0<\delta<\min(D,e^{-1})$, set $\Gamma_\delta=|\log\delta|^{-1}$. Let $\omega_{i,\delta}(\cdot,0)\in C_c^\infty(\HH)$ satisfy, for $1\le i\le N$,
\begin{equation}\label{eq:ring-hypotheses}
 \begin{aligned}
  \supp\omega_{i,\delta}(\cdot,0)&\subset B((r_i,z_i),\delta),\\
  a_i\omega_{i,\delta}(Y,0)&\ge0,\\
  \int_\HH\omega_{i,\delta}(Y,0)\dd Y&=a_i\Gamma_\delta,\\
  |\omega_{i,\delta}(Y,0)|&\le M\Gamma_\delta\delta^{-2}.
 \end{aligned}
\end{equation}
Let $u_\delta$ be the global smooth axisymmetric Euler solution without swirl with initial velocity
\[
 u_\delta(\cdot,0)
 =\BS\left(\left(\sum_{i=1}^N\omega_{i,\delta}(\cdot,0)\right)e_\theta\right),
\]
and let $\omega_{i,\delta}$ be the components transported separately by $u_\delta$ according to~\eqref{eq:transport}. Put
\[
 X_i(t)=\left(r_i,z_i+\frac{a_i t}{4\pi r_i}\right).
\]
For every fixed $T>0$, each fixed $t\in[0,T]$ and every $\eta>0$,
\begin{equation}\label{eq:ring-concentration}
 \lim_{\delta\to0}\frac1{|a_i|\Gamma_\delta}
 \int_{\HH\setminus B(X_i(t),\eta)}
       |\omega_{i,\delta}(Y,t)|\dd Y=0,
 \qquad 1\le i\le N.
\end{equation}
Moreover, for every $0<k<1/4$ there are $C_{T,k}>0$ and $\delta_0>0$ such that
\begin{equation}\label{eq:ring-radial-support}
  \supp\omega_{i,\delta}(\cdot,t)
  \subset\{(r,z)\in\HH\mid |r-r_i|\le C_{T,k}|\log\delta|^{-k}\},
\end{equation}
for all $t\in[0,T]$, $0<\delta<\delta_0$ and $1\le i\le N$.
The constants may depend on $N,D,M$, the fixed centres $(r_i,z_i)$ and intensities $a_i$, as well as on $T$ and $k$, but not on $\delta$.
\end{lemma}

In Section~\ref{sec:low} we use~\eqref{eq:ring-concentration} at $t=0$ and $t=4\pi$. To estimate the velocity due to the small amount of vorticity outside $B(X_i(t),\eta)$, we also need~\eqref{eq:ring-radial-support}. Indeed, for $1<p<2$ the $L^p$ norm of the velocity induced by a circular filament of unit circulation grows like $r^{3/p-1}$ with its radius $r$ and is independent of its height, as we show in~\eqref{eq:filscale}.

\subsection{Decomposition of the Biot--Savart kernel in the meridional plane}
Near the core of a thin ring, the leading contribution to the velocity comes from the planar Biot--Savart kernel. We isolate this term and bound the remainder in terms of the circulation and the maximum vorticity. The oddness of the planar kernel will be important in the moment estimates of Section~\ref{sec:coupling}. For related estimates see~\cite{GS15,GS19,GS24,BCM}.

Here $B(Y,a)$ denotes the disk of radius $a$ about $Y$ in the meridional plane. In planar convolutions we extend the vorticity by zero outside $\HH$.

For $s>0$ and distinct points $Y=(r,z)$, $Y'=(r',z')$ in $\HH$, define
\begin{equation}\label{eq:green-kernel}
 \begin{aligned}
  F(s)=\int_0^\pi\frac{\cos\theta}{\sqrt{s+2(1-\cos\theta)}}\dd\theta,\\
  G(Y,Y')=\sqrt{rr'}F\left(\frac{|Y-Y'|^2}{rr'}\right).
 \end{aligned}
\end{equation}
The Newton potential of $\omega e_\theta$ is purely azimuthal. Writing $\boldsymbol A=(-\Delta)^{-1}(\omega e_\theta)=A^\theta e_\theta$ and integrating in cylindrical coordinates, we find
\[
 A^\theta(r,z)=\frac1{4\pi}\int_\HH\int_0^{2\pi}
 \frac{r'\cos\theta\,\omega(r',z')}{\sqrt{|Y-Y'|^2+2rr'(1-\cos\theta)}}
 \dd\theta\dd Y'.
\]
Set $\psi_\omega=rA^\theta$. Reflection about $\theta=\pi$ reduces the angular integral to twice the integral over $[0,\pi]$. By~\eqref{eq:green-kernel} and the cylindrical curl formula for $A^\theta e_\theta$, the Stokes streamfunction and the velocity are given by
\begin{equation}\label{eq:stream}
 \begin{aligned}
  \psi_\omega(Y)=\frac1{2\pi}\int_\HH G(Y,Y')\omega(Y')\dd Y',\\
  v=\BS(\omega e_\theta)=\frac1r(-\partial_z\psi_\omega,\partial_r\psi_\omega).
 \end{aligned}
\end{equation}
Thus the kernel with respect to the meridional measure $\dd Y'$ is determined by
\begin{equation}\label{eq:meridional-kernel}
 \begin{aligned}
 v(Y)&=\int_\HH\mathcal K(Y,Y')\omega(Y')\dd Y',\\
 \mathcal K(Y,Y')
 &=\frac1{2\pi r}
       \bigl(-\partial_zG(Y,Y'),\partial_rG(Y,Y')\bigr).
 \end{aligned}
\end{equation}

The next lemma singles out the odd planar kernel in~\eqref{eq:meridional-kernel} and estimates the velocity induced by the remainder.

\begin{lemma}\label{lem:kernel}
As $s\downarrow0$,
\begin{align}
 F(s)&=-\tfrac12\log s+c_F+O(s(1+|\log s|)),\label{eq:F}\\*
 sF'(s)&=-\tfrac12+O(s(1+|\log s|)).\label{eq:Fprime}
\end{align}
Put
\[
 J=\begin{pmatrix}0&1\\-1&0\end{pmatrix},\qquad
 K(Y)=\frac{JY}{2\pi|Y|^2}.
\]
For any fixed bounded region $\mathcal D\Subset\HH$ and all distinct $Y,Y'\in\mathcal D$,
\begin{equation}\label{eq:kernelrem}
 \begin{aligned}
  \mathcal K(Y,Y')&=K(Y-Y')+K_{\rm rem}(Y,Y'),\\
  |K_{\rm rem}(Y,Y')|&\le C(1+|\log|Y-Y'||).
 \end{aligned}
\end{equation}
Suppose $0<\delta<1$ and $\omega\ge0$ is supported in $\mathcal D$, with $\int_{\HH}\omega(Y)\dd Y=\Gamma>0$ and $\norm{\omega}_{L^\infty(\HH)}\le C_0\Gamma\delta^{-2}$. Then on $\mathcal D$ we have
\begin{equation}\label{eq:remainder}
 \begin{aligned}
  \BS(\omega e_\theta)&=K*\omega+\mathcal R_\delta,\\
  \norm{\mathcal R_\delta}_{L^\infty(\mathcal D)}&\le C\Gamma\ell_\delta,
  \qquad \ell_\delta=1+|\log\delta|.
 \end{aligned}
\end{equation}
The constants depend on $\mathcal D$ and, in~\eqref{eq:remainder}, on $C_0$, but not on $\Gamma$ or $\delta$.
\end{lemma}

\begin{proof}
The change of variables $q=2\sin(\theta/2)$ in~\eqref{eq:green-kernel} gives
\[
 F(s)=\int_0^2\frac{a(q)}{\sqrt{s+q^2}}\dd q,
 \qquad a(q)=\frac{1-q^2/2}{\sqrt{1-q^2/4}}.
\]
Write $F=I+R_F$, where
\[
 I(s)=\int_0^1\frac{\dd q}{\sqrt{s+q^2}}
 =\operatorname{arsinh}(s^{-1/2})
 =-\tfrac12\log s+\log 2+O(s),
 \qquad sI'(s)=-\frac{1}{2\sqrt{1+s}}.
\]
Since $a(q)-1=O(q^2)$ on $[0,1]$ and $a\in L^1(1,2)$, dominated convergence gives a finite limit $R_F(0)$ as $s\downarrow0$. Differentiating the remainder and splitting the integral over $[0,1]$ at $q=\sqrt{s}$ gives
\[
 |R_F'(s)|\le C\left(1+s^{-3/2}\int_0^{\sqrt{s}} q^2\dd q
               +\int_{\sqrt{s}}^1\frac{\dd q}{q}\right)
 \le C(1+|\log s|).
\]
Thus $R_F(s)-R_F(0)=O(s(1+|\log s|))$, which proves~\eqref{eq:F} and~\eqref{eq:Fprime} with $c_F=\log 2+R_F(0)$.

For $s=|Y-Y'|^2/(rr')$ we have
\[
 \nabla_Y s=\frac{2(Y-Y')}{rr'}-\frac{s}{r}(1,0).
\]
In~\eqref{eq:meridional-kernel}, the first term on the right combined with the leading term $-1/(2s)$ of $F'(s)$ gives $\sqrt{r'/r}\,K(Y-Y')$. The clockwise rotation $J$ follows from the order $(r,z)$ of the coordinates and the convention $\omega=\partial_z u^r-\partial_r u^z$. By~\eqref{eq:F}--\eqref{eq:Fprime}, differentiating $\sqrt{rr'}$ in $G$ gives at most a logarithmic singularity, while $sF'(s)$ stays bounded. The error in $F'(s)$ contributes $O(|Y-Y'|(1+|\log|Y-Y'||))$ near the diagonal. The kernel is smooth away from the diagonal, so on $\mathcal D$,
\[
 \left|\mathcal K(Y,Y')-\sqrt{\frac{r'}r}\,K(Y-Y')\right|
 \le C(1+|\log|Y-Y'||).
\]
Since $\mathcal D$ is separated from the axis, $\sqrt{r'/r}-1=O(|r-r'|)$. Replacing $\sqrt{r'/r}$ by one thus adds a bounded term, proving~\eqref{eq:kernelrem}.

For~\eqref{eq:remainder}, write $d=|Y-Y'|$ for distinct $Y,Y'\in\mathcal D$. We have
\[
 |\log d|\le C_{\mathcal D}+|\log\delta|+\mathbf{1}_{\{d<\delta\}}\log(\delta/d).
\]
The first two terms contribute at most $C\Gamma\ell_\delta$ after integration against $\omega(Y')\dd Y'$. For the last term we use
\[
 \int_{\{y\in\R^2\mid |y|<\delta\}}
       \log\frac\delta{|y|}\dd y=\frac\pi2\delta^2.
\]
Its contribution is thus at most $C_0\Gamma\delta^{-2}(\pi\delta^2/2)$, as required.
\end{proof}

\section{Velocity amplification for \texorpdfstring{$p>2$}{p > 2}}\label{sec:above}
In this section we prove that the $L^p$ norm of the Euler velocity can increase by an arbitrarily large factor when $p>2$. More precisely, Proposition~\ref{prop:high} gives a lower bound of order $G^{1/2}$ for the amplification ratio, where $G=R(T)/R(0)$ measures the radial expansion along a trajectory of the background flow.

\subsection{An exterior trajectory with large radial growth}\label{sec:background}
Our first task is to find a trajectory that stays outside the support of the background vorticity and for which $R(T)/R(0)$ is arbitrarily large. Lemma~\ref{lem:radial-growth} gives growth of the outer radius of the support itself. We obtain the required exterior trajectory by perturbing the starting point of a boundary particle.

\begin{lemma}\label{lem:background}
There is a fixed global smooth axisymmetric Euler solution $\bar u$ without swirl, with smooth compactly supported initial vorticity, having the following property. For every $G_*>1$, there are a finite $T>0$ and a meridional material trajectory $X(t)=(R(t),Z(t))$ such that
\[
 G=R(T)/R(0)>G_*.
\]
On $[0,T]$, the trajectory has positive distance from the axis and from the support of the background vorticity. The solution is continuous with values in every $H^m(\R^3)$ and $W^{m,q}(\R^3)$, $1<q<\infty$, on finite intervals.
\end{lemma}
\begin{proof}
For the background flow we take two vortex rings of opposite circulation, symmetric about the plane $z=0$. Choose a nonzero nonnegative radial function $\chi\in C_c^\infty(B_{1/4}(0))$ on $\R^2$, and set
\begin{equation}\label{eq:antiparallel-data}
 \begin{aligned}
  \bar\omega_0(r,z)
  &=r\left[\chi\!\left(r-\tfrac32,z+1\right)
           -\chi\!\left(r-\tfrac32,z-1\right)\right],\\
  \bar u(\cdot,0)&=\BS(\bar\omega_0e_\theta).
 \end{aligned}
\end{equation}
The two rings in Figure~\ref{fig:motion} lie in $1<r<2$ initially. The vector vorticity is smooth and divergence free, so Lemma~\ref{lem:global-axisymmetric} gives a global smooth solution. Since $\bar\omega_0$ is odd in $z$ and nonpositive and nontrivial on $z>0$, both moments in Lemma~\ref{lem:radial-growth} are strictly positive. The integrability assumptions follow from the support condition. Thus, writing $\mathcal S_t=\supp\curl\bar u(\cdot,t)$, we have
\[
 R_*(t):=\max_{x\in\mathcal S_t} r(x)\longrightarrow\infty
 \qquad (t\to\infty).
\]

Let $\Phi$ be the three-dimensional flow of $\bar u$. Transport of $\bar\omega/r$ gives $\mathcal S_t=\Phi(\mathcal S_0,t)$. Given $G_*>1$, choose $T$ with $R_*(T)>6G_*$ and take $x_*\in\mathcal S_T$ with $r(x_*)=R_*(T)$. The point $x_*$ lies on $\partial\mathcal S_T$, since increasing its radius takes it outside $\mathcal S_T$. Its preimage $a_*=\Phi(\cdot,T)^{-1}(x_*)$ belongs to $\partial\mathcal S_0$ and satisfies $1<r(a_*)<2$. By continuity we can take $a\notin\mathcal S_0$ so close to $a_*$ that
\[
 \tfrac12<r(a)<3,
 \qquad r(\Phi(a,T))>3G_*.
\]
Thus $X(t)=(r(\Phi(a,t)),z(\Phi(a,t)))$ satisfies $R(T)/R(0)>G_*$. The inverse Lipschitz bound for the flow gives, for $0\le t\le T$,
\begin{equation}\label{eq:background-gap}
 \operatorname{dist}(\Phi(a,t),\mathcal S_t)
 \ge \exp\!\left(-\int_0^T\norm{\nabla\bar u(\cdot,s)}_{L^{\infty}(\R^3)}\dd s\right)
      \operatorname{dist}(a,\mathcal S_0)>0.
\end{equation}
Applying the same estimate to the invariant axis gives $\inf_{0\le t\le T}R(t)>0$. For axisymmetric sets, three-dimensional distance agrees with meridional distance, so these estimates give the required gaps in $\HH$. The asserted regularity follows from compact vorticity support on finite intervals and \eqref{eq:farfield}.
\end{proof}

The initial background in~\eqref{eq:antiparallel-data} is fixed. The time $T$, the exterior trajectory and the lower bounds on the two distances may depend on $G_*$. Only the reference solution must satisfy the sign and symmetry assumptions of Lemma~\ref{lem:radial-growth}.

\subsection{Vortex core localization and background stability}\label{sec:coupling}
In this subsection we show that a thin vortex core can follow the trajectory found in Lemma~\ref{lem:background} even after we take its effect on the background flow into account. Lemma~\ref{lem:coupling} controls both the support of the core and the change in the background velocity. We state it for a core prescribed at time zero and apply it in reversed time in Section~\ref{sec:high}.

The only geometric condition on $X$ is that it stay a positive distance from both the axis and the background vorticity. In particular, $R(t)$ need not be monotone.

Fix a nonnegative radial function $\rho\in C_c^\infty(\R^2)$ with $\supp\rho\subset B_1(0)$ and $\int_{\R^2}\rho(y)\dd y=1$.

\begin{lemma}\label{lem:coupling}
Let $\bar u$ be a fixed smooth finite-energy axisymmetric Euler solution without swirl on $[0,T]$, with smooth compactly supported initial vorticity and $\bar u\in C([0,T];H^m(\R^3))$ for every integer $m\ge0$. Let $X$ be a meridional trajectory of $\bar u$ on $[0,T]$ having positive distance from the axis and from the background vorticity support. Fix $0<\kappa<1$, put $\Gamma=\delta^\kappa$, and define
\begin{equation}\label{eq:coredata}
 \begin{aligned}
  \omega_\delta(Y,0)&=\Gamma\delta^{-2}\rho((Y-X(0))/\delta),\\
  u_\delta(\cdot,0)&=\bar u(\cdot,0)+\BS(\omega_\delta(\cdot,0)e_\theta).
 \end{aligned}
\end{equation}
Let $u_\delta$ be the corresponding global smooth Euler solution. Evolve the two initial vorticities by the vorticity equation with velocity $u_\delta$ and write
\[
 \begin{aligned}
  \curl u_\delta&=\boldsymbol{\omega}_\delta^{\mathrm b}+\omega_\delta e_\theta,
  \\
  u_\delta&=u_\delta^{\mathrm b}+v_\delta,\\
  u_\delta^{\mathrm b}&=\BS\boldsymbol{\omega}_\delta^{\mathrm b},
  \\
  v_\delta&=\BS(\omega_\delta e_\theta).
 \end{aligned}
\]
For every fixed integer $s\ge5$, if $\delta$ is sufficiently small, then
\begin{align}
 \sup_{0\le t\le T}\norm{u_\delta^{\mathrm b}(\cdot,t)-\bar u(\cdot,t)}_{H^{s+1}(\R^3)}
    &\le C_{\bar u,T,s}\Gamma,\label{eq:bgclose}\\
 \supp\omega_\delta(\cdot,t)&\subset B(X(t),h_\delta),
 \qquad h_\delta=C_{\bar u,T,\kappa}\Gamma^{1/4},\label{eq:support}\\
 0\le\omega_\delta(Y,t)&\le C_{\bar u,T}\Gamma\delta^{-2}.\label{eq:finfty}
\end{align}

The two vorticity supports remain separated. The constants and the smallness threshold for $\delta$ may depend on the fixed trajectory $X$, its separation from the axis and the background vorticity, the profile $\rho$, and the indicated regularity parameters. They do not depend on higher Sobolev norms of $u_\delta$.
\end{lemma}
\begin{proof}
We use a bootstrap argument. As long as the two supports stay apart, we can control the perturbation of the background flow. The resulting Lipschitz bound on $u_\delta^{\mathrm b}$ will in turn keep the core close to $X$.

Write $\bar{\boldsymbol\omega}=\curl\bar u$ and set
\[
 \boldsymbol\eta_\delta=\boldsymbol\omega_\delta^{\mathrm b}-\bar{\boldsymbol\omega},
 \qquad w_\delta=u_\delta^{\mathrm b}-\bar u=\BS\boldsymbol\eta_\delta.
\]
Choose $d_*>0$ so that $X$ stays at distance greater than $10d_*$ from the axis and from $\supp\bar{\boldsymbol\omega}$ throughout $[0,T]$. Denote by $N_d(S)$ the open $d$-neighborhood of $S$. Let $[0,t_{\rm b})$, $t_{\rm b}\le T$, be the maximal interval on which
\[
 \begin{gathered}
 \supp\boldsymbol\omega_\delta^{\mathrm b}(\cdot,t)
 \subset N_{d_*}(\supp\bar{\boldsymbol\omega}(\cdot,t)),\\
 \supp\omega_\delta(\cdot,t)\subset B(X(t),d_*),
 \qquad \norm{\boldsymbol\eta_\delta(\cdot,t)}_{H^s}<1.
 \end{gathered}
\]
These conditions hold initially for small $\delta$. We shall improve all three bounds with constants independent of $t_{\rm b}$.

\smallskip\noindent\textbf{Step 1. Stability of the background flow.}
Let $S_\delta(t)$ be the union of the supports of $\boldsymbol\omega_\delta^{\mathrm b}(\cdot,t)$ and $\bar{\boldsymbol\omega}(\cdot,t)$ in $\R^3$. It lies in a fixed ball and is at distance at least $8d_*$ from the core. Since $r$ is bounded on the core and its circulation is conserved,
\[
 \norm{\omega_\delta e_\theta}_{L^1(\R^3)}
 =2\pi\int_\HH r\omega_\delta(Y,t)\dd Y\le C\Gamma.
\]
Differentiating the Biot--Savart kernel away from the core gives
\[
 \sup_{x\in S_\delta(t)}|\nabla^j v_\delta(x,t)|
 \le C_j d_*^{-2-j}\norm{\omega_\delta e_\theta}_{L^1(\R^3)}
 \le C\Gamma,\qquad 0\le j\le s+1.
\]
We also have
\[
 \norm{w_\delta}_{H^{s+1}(\R^3)}\le C\norm{\boldsymbol\eta_\delta}_{H^s(\R^3)}.
\]
Indeed, at low frequencies we use $\norm{\boldsymbol\eta_\delta}_1\le C\norm{\boldsymbol\eta_\delta}_2$ and the local square integrability of $|\xi|^{-1}$ in three dimensions. At high frequencies $\BS$ gains one derivative.

Subtracting the two background vorticity equations, we obtain
\[
 \begin{aligned}
 \partial_t\boldsymbol\eta_\delta+u_\delta\cdot\nabla\boldsymbol\eta_\delta
 ={}&\boldsymbol\eta_\delta\cdot\nabla u_\delta
 -(w_\delta+v_\delta)\cdot\nabla\bar{\boldsymbol\omega}\\
 &+\bar{\boldsymbol\omega}\cdot\nabla(w_\delta+v_\delta).
 \end{aligned}
\]
Apply $\partial^\alpha$, $|\alpha|\le s$, and take the $L^2(\R^3)$ inner product with $\partial^\alpha\boldsymbol\eta_\delta$. The transport term $u_\delta\cdot\nabla\partial^\alpha\boldsymbol\eta_\delta$ drops out since $\diver u_\delta=0$. In the commutator
\[
 [\partial^\alpha,v_\delta\cdot\nabla]\boldsymbol\eta_\delta
 =\sum_{0<\beta\le\alpha}\binom{\alpha}{\beta}
 (\partial^\beta v_\delta)\cdot\nabla\partial^{\alpha-\beta}\boldsymbol\eta_\delta,
\]
the second factor is supported in $S_\delta(t)$ and contains at most $s$ derivatives. The same support restriction applies to every product involving $v_\delta$ on the right-hand side. Hence
\[
 \norm{[\partial^\alpha,v_\delta\cdot\nabla]\boldsymbol\eta_\delta}_2
 +\norm{\boldsymbol\eta_\delta\cdot\nabla v_\delta}_{H^s}
 \le C\Gamma\norm{\boldsymbol\eta_\delta}_{H^s},
\]
and the two products of $v_\delta$ with $\bar{\boldsymbol\omega}$ are bounded by $C\Gamma$ in $H^s$. For the remaining terms, the Sobolev product and commutator estimates apply with $u_\delta^{\mathrm b}=\bar u+w_\delta$. Using $\norm{\boldsymbol\eta_\delta}_{H^s}<1$, we find
\[
 \frac{\dd}{\dd t}\norm{\boldsymbol\eta_\delta}_{H^s}^2
 \le C\norm{\boldsymbol\eta_\delta}_{H^s}^2+C\Gamma\norm{\boldsymbol\eta_\delta}_{H^s}
 \le C\bigl(\norm{\boldsymbol\eta_\delta}_{H^s}^2+\Gamma^2\bigr).
\]
Since $\boldsymbol\eta_\delta(\cdot,0)=0$, Gronwall's inequality gives
$\norm{\boldsymbol\eta_\delta}_{H^s}+\norm{w_\delta}_{H^{s+1}}\le C_T\Gamma$ for $t<t_{\rm b}$.

Let $\Phi_\delta$ and $\bar\Phi$ be the flows of $u_\delta$ and $\bar u$. For $a\in\supp\bar{\boldsymbol\omega}(\cdot,0)$ we have $\Phi_\delta(a,t)\in S_\delta(t)$, where $|w_\delta+v_\delta|\le C_T\Gamma$. Thus
\[
 |\Phi_\delta(a,t)-\bar\Phi(a,t)|
 \le C_T\Gamma t+\int_0^t\norm{\nabla\bar u(\cdot,s)}_\infty
       |\Phi_\delta(a,s)-\bar\Phi(a,s)|\dd s.
\]
By Gronwall's inequality, $|\Phi_\delta(a,t)-\bar\Phi(a,t)|\le C_T\Gamma$ uniformly in $a$ and $t<t_{\rm b}$.

\smallskip\noindent\textbf{Step 2. Moment estimates for the core.}
We measure distances from the trajectory of the perturbed background velocity,
\[
 \dot X_\delta(t)=u_\delta^{\mathrm b}(X_\delta(t),t),\qquad X_\delta(0)=X(0).
\]
By the background estimate just proved and Sobolev embedding, $\norm{u_\delta^{\mathrm b}-\bar u}_{W^{1,\infty}(\R^3)}\le C_T\Gamma$. Comparing $X_\delta$ with $X$ up to the first exit from $B(X(t),d_*)$ gives $|X_\delta-X|\le C_T\Gamma$, ruling out such an exit for small $\delta$. On the core, $r$ is bounded above and away from zero, so transport of $\omega_\delta/r$ gives~\eqref{eq:finfty}.

We use the moment method of Butt\`a, Cavallaro and Marchioro~\cite{BCM}. For a related estimate see Chen and Xie~\cite[Section~3.2]{ChenXie26}. For integers $n\ge1$ set
\[
 I_{n,\delta}(t)=\Gamma^{-1}\int_\HH|Y-X_\delta(t)|^{2n}\omega_\delta(Y,t)\dd Y,
 \qquad I_{0,\delta}(t)=1.
\]
The core particles move with $u_\delta$. Differentiating the moment and integrating by parts in the conservation law~\eqref{eq:transport}, we obtain
\begin{equation}\label{eq:moment-identity}
 \begin{aligned}
 I_{n,\delta}'(t)
 =\frac{2n}{\Gamma}\int_\HH
 &|Y-X_\delta(t)|^{2n-2}(Y-X_\delta(t))\\
 &\quad\cdot\bigl(u_\delta(Y,t)-\dot X_\delta(t)\bigr)
       \omega_\delta(Y,t)\dd Y.
 \end{aligned}
\end{equation}
There is no boundary term since the core stays away from the axis. By Lemma~\ref{lem:kernel}, the relative velocity in~\eqref{eq:moment-identity} is
\[
 u_\delta(Y,t)-\dot X_\delta(t)
 =u_\delta^{\mathrm b}(Y,t)-u_\delta^{\mathrm b}(X_\delta(t),t)
   +(K*\omega_\delta)(Y,t)+\mathcal R_\delta(Y,t),
\]
where $|\mathcal R_\delta|\le C\Gamma\ell_\delta$. The difference of the two background velocities is bounded by $C|Y-X_\delta(t)|$, so its contribution to~\eqref{eq:moment-identity} is at most $C_nI_{n,\delta}$.

Put $y=Y-X_\delta(t)$, $y'=Y'-X_\delta(t)$ and $a_n(y)=|y|^{2n-2}y$. Interchanging $Y$ and $Y'$ and using the oddness of $K$, we write the planar contribution as
\[
 \frac n\Gamma\iint_{\HH\times\HH}
 [a_n(y)-a_n(y')]\cdot K(y-y')\,
 \omega_\delta(Y,t)\omega_\delta(Y',t)\dd Y\dd Y'.
\]
For $n=1$, this vanishes because $(y-y')\cdot K(y-y')=0$. For $n\ge2$, the estimate
\[
 |a_n(y)-a_n(y')|\le C_n|y-y'|(|y|+|y'|)^{2n-2}
\]
cancels the kernel singularity and bounds the contribution by $C_n\Gamma I_{n-1,\delta}$. For the remainder, H\"older's inequality with respect to the probability measure $\Gamma^{-1}\omega_\delta(Y,t)\dd Y$ on $\HH$, followed by Young's inequality, gives
\[
 \begin{aligned}
 \frac{2n}{\Gamma}\left|\int_\HH
    a_n(Y-X_\delta(t))\cdot\mathcal R_\delta(Y,t)
                 \omega_\delta(Y,t)\dd Y\right|
 &\le C_n\Gamma\ell_\delta I_{n,\delta}(t)^{1-1/(2n)}\\
 &\le C_nI_{n,\delta}(t)+C_n(\Gamma\ell_\delta)^{2n}.
 \end{aligned}
\]
Hence
\begin{equation}\label{eq:momentrec}
 I_{n,\delta}'\le C_nI_{n,\delta}+C_n\Gamma I_{n-1,\delta}
                  +C_n(\Gamma\ell_\delta)^{2n}.
\end{equation}
For $n\ge2$, H\"older's inequality for the same probability measure gives
$I_{n-1,\delta}\le I_{n,\delta}^{1-1/n}$. Hence
\[
 \Gamma I_{n-1,\delta}\le C_n\bigl(I_{n,\delta}+\Gamma^n\bigr).
\]
This bound also holds for $n=1$. Since $(\Gamma\ell_\delta)^2=o(\Gamma)$ and $I_{n,\delta}(0)\le\delta^{2n}\le\Gamma^n$, Gronwall's inequality in~\eqref{eq:momentrec} yields
\begin{equation}\label{eq:coarsemoment}
 \sup_{0\le t<t_{\rm b}} I_{n,\delta}(t)\le C_{n,T}\Gamma^n.
\end{equation}

\smallskip\noindent\textbf{Step 3. The support of the core and closure of the bootstrap.}
The moment bound allows a small amount of vorticity far from $X_\delta$. To control the whole support, put
\[
 d(t)=\max_{Y\in\supp\omega_\delta(\cdot,t)}|Y-X_\delta(t)|.
\]
Since the support is transported by a smooth flow, $d$ is locally Lipschitz. Its upper right Dini derivative $D^+d(t)$ is bounded by the largest outward relative velocity among the maximizing particles.

Fix a maximizing point $Y$. The integral defining $K*\omega_\delta$ over $|Y-Y'|\ge d/2$ is bounded by $C\Gamma/d$. In the remaining disk the kernel is singular, but every $Y'$ is at least $d/2$ from $X_\delta(t)$. Put
\[
 g(Y')=\omega_\delta(Y',t)\mathbf1_{\HH\cap B(Y,d/2)}(Y'),
\]
extended by zero to $\R^2$. Applying~\eqref{eq:coarsemoment} to the mass in this disk and using~\eqref{eq:finfty} gives
\[
 \begin{aligned}
 \norm{g}_{L^1(\R^2)}
 &\le 2^{2n}\Gamma d^{-2n}I_{n,\delta}(t)
 \le C_{n,T}\Gamma^{n+1}d^{-2n},\\
 \norm{g}_{L^\infty(\R^2)}&\le C\Gamma\delta^{-2}.
 \end{aligned}
\]
Splitting the integral below at $|Y-Y'|=s$ gives the bound $Cs\norm{g}_\infty+Cs^{-1}\norm{g}_1$. Taking $s=(\norm{g}_1/\norm{g}_\infty)^{1/2}$ when $g\ne0$, we obtain
\[
 \begin{aligned}
 \int_{\R^2}\frac{g(Y')}{|Y-Y'|}\dd Y'
 &\le C\norm{g}_{L^\infty(\R^2)}^{1/2}\norm{g}_{L^1(\R^2)}^{1/2}\\
 &\le C_{n,T}\Gamma^{1+n/2}\delta^{-1}d^{-n}.
 \end{aligned}
\]
The same estimate holds trivially for $g=0$. Adding the background and remainder terms, we conclude that
\[
 D^+d\le Cd+C\Gamma/d
       +C_{n,T}\Gamma^{1+n/2}\delta^{-1}d^{-n}+C\Gamma\ell_\delta.
\]
The factor $\delta^{-1}$ in the third term determines how many moments we need. Choose an integer $n$ with $\kappa(3+n)/4>1$. For $d\ge\Gamma^{1/4}$ the last three terms, divided by $\Gamma^{1/4}$, are bounded respectively by
\[
 C\Gamma^{1/2},\qquad
 C_{n,T}\delta^{\kappa(3+n)/4-1},\qquad
 C\Gamma^{3/4}\ell_\delta.
\]
All three bounds tend to zero. The barrier $b(t)=2e^{(C+1)t}\Gamma^{1/4}$ satisfies $d(0)\le\delta<b(0)$ and $D^+d<b'$ whenever $d=b$. Thus $d\le b$. Since $|X_\delta-X|\le C_T\Gamma$, we obtain~\eqref{eq:support} for $t<t_{\rm b}$.

For sufficiently small $\delta$, both the displacement of the background particles relative to $\bar\Phi$ and the radius $h_\delta$ are less than $d_*/2$, while $\norm{\boldsymbol\eta_\delta}_{H^s}\le C_T\Gamma<1/2$. If $t_{\rm b}<T$, continuity would extend all three bootstrap bounds beyond $t_{\rm b}$. Thus $t_{\rm b}=T$, and~\eqref{eq:bgclose}--\eqref{eq:finfty} hold on $[0,T]$.
\end{proof}

\subsection{Terminal core construction and velocity amplification}\label{sec:high}
We now prove the amplification estimate for $p>2$. To bound the final $L^p$ norm from below, we need to locate the circulation on the scale of the core radius $\delta$. If we prescribe the core at time zero, Lemma~\ref{lem:coupling} only places it within $h_\delta\gg\delta$ of $X(T)$. A circulation estimate on the annulus of radii $h_\delta$ and $2h_\delta$ would give a lower bound of order $R(T)^{1/p}\Gamma h_\delta^{2/p-1}$, losing a factor $(\delta/h_\delta)^{1-2/p}\to0$.

We therefore prescribe the core at time $T$ and solve the Euler equations backwards. The initial cross section may be distorted, but the following estimate for the planar part of the velocity uses only the circulation and the maximum vorticity.

\begin{lemma}\label{lem:planar-upper}
Let $2<p<\infty$, $f\ge0$, $\int_{\R^2}f(Y)\dd Y=\Gamma>0$, and $\norm{f}_{L^\infty(\R^2)}=M<\infty$. Then
\begin{equation}\label{eq:planar-upper}
 \norm{K*f}_{L^p(\R^2)}
 \le C_p\Gamma^{1/2+1/p}M^{1/2-1/p}.
\end{equation}
\end{lemma}
\begin{proof}
Integration in polar coordinates gives, for $s>0$,
\[
 \norm{K\mathbf1_{|Y|<s}}_{L^1(\R^2)}=s,\qquad
 \norm{K\mathbf1_{|Y|\ge s}}_{L^p(\R^2)}\le C_ps^{2/p-1}.
\]
The integral $\int_s^\infty r^{1-p}\dd r$ in the second estimate is finite precisely for $p>2$.
Using $\norm{f}_{L^p(\R^2)}\le\Gamma^{1/p}M^{1-1/p}$ and Young's inequality, we obtain
\[
 \norm{K*f}_{L^p(\R^2)}\le s\Gamma^{1/p}M^{1-1/p}
                       +C_p\Gamma s^{2/p-1}.
\]
Taking $s=(\Gamma/M)^{1/2}$ gives~\eqref{eq:planar-upper}.
\end{proof}

To prove the next proposition, we use Lemma~\ref{lem:planar-upper} to estimate the planar part of the initial velocity and Stokes' theorem to bound the final $L^p$ norm from below.

\begin{proposition}\label{prop:high}
Fix $2<p<\infty$, and let $\bar u,X,[0,T]$ satisfy the background and separation hypotheses of Lemma~\ref{lem:coupling}, with $G=R(T)/R(0)>1$. There is a family of global smooth finite-energy axisymmetric Euler solutions $u_\delta$ without swirl, with smooth compactly supported initial vorticity, such that
\begin{equation}\label{eq:gain}
 \liminf_{\delta\to0}
 \frac{\norm{u_\delta(\cdot,T)}_{L^p(\R^3)}}{\norm{u_\delta(\cdot,0)}_{L^p(\R^3)}}
 \ge c_{p,\rho}G^{1/2}.
\end{equation}
Here $c_{p,\rho}>0$ is independent of the background, $G$ and $T$. For the background of Lemma~\ref{lem:background}, we can achieve any prescribed amplification by first choosing a trajectory and time with sufficiently large $G$ and then taking $\delta$ small.
\end{proposition}
\begin{proof}
Fix the background, trajectory and time $T$, and write $R_0=R(0)$ and $R_T=R(T)$. Set
\[
 \alpha=1-\frac2p>0,\qquad \kappa=\frac\alpha2,\qquad
 \Gamma=\delta^\kappa.
\]
Then $\Gamma\to0$, as required for localization, while $\Gamma\delta^{-\alpha}=\delta^{-\alpha/2}\to\infty$. On dividing the velocity norms by $\Gamma\delta^{-\alpha}$, the contribution of the fixed background will tend to zero.

\smallskip\noindent\textbf{Step 1. Backward construction of the vortex core.}
Prescribe the terminal core magnitude and velocity by
\begin{equation}\label{eq:terminal-data}
 \begin{aligned}
  f_{\delta,T}(Y)&=\Gamma\delta^{-2}\rho((Y-X(T))/\delta),\\
  u_\delta(\cdot,T)&=\bar u(\cdot,T)-\BS(f_{\delta,T}e_\theta).
 \end{aligned}
\end{equation}
The minus sign in~\eqref{eq:terminal-data} makes the core positive in the reversed time $\tau=T-t$. Apply Lemma~\ref{lem:coupling} with $s=5$ to $-\bar u(\cdot,T-\tau)$, $X(T-\tau)$ and $f_{\delta,T}$. If $\widetilde u_\delta$ denotes the resulting solution, then
\[
 u_\delta(x,t)=-\widetilde u_\delta(x,T-t)
\]
has the prescribed terminal data and extends globally forward from $t=0$ by Lemma~\ref{lem:global-axisymmetric}. In the original time variable we have
\begin{equation}\label{eq:terminal-decomposition}
 \begin{aligned}
  &u_\delta=u_\delta^{\mathrm b}-\BS(f_\delta e_\theta),\\
  &f_\delta(\cdot,T)=f_{\delta,T},\\
  &u_\delta^{\mathrm b}(\cdot,T)=\bar u(\cdot,T).
 \end{aligned}
\end{equation}
Here $f_\delta\ge0$ is the magnitude of the core vorticity $-f_\delta e_\theta$. Both vorticity components satisfy the vorticity equation with velocity $u_\delta$. With $h_\delta=C\Gamma^{1/4}$, the $H^6$ and support estimates in Lemma~\ref{lem:coupling} give
\begin{equation}\label{eq:reverse-localization}
 \begin{aligned}
  &\sup_{0\le t\le T}\norm{u_\delta^{\mathrm b}(\cdot,t)-\bar u(\cdot,t)}_{H^6(\R^3)}\le C\Gamma,\\
  &\supp f_\delta(\cdot,t)\subset B(X(t),h_\delta).
 \end{aligned}
\end{equation}

\smallskip\noindent\textbf{Step 2. Upper bound for the initial norm.}
By~\eqref{eq:transport}, $\int_\HH f_\delta(Y,0)\dd Y=\Gamma$ and $f_\delta/r$ is constant along trajectories of $u_\delta$. For a core particle with endpoints $Y_0=(r_0,z_0)$ and $Y_T=(r_T,z_T)$,
\[
 f_\delta(Y_0,0)=f_{\delta,T}(Y_T)\frac{r_0}{r_T}.
\]
We only need the bound $r_0\le R_0+h_\delta$ from~\eqref{eq:reverse-localization}. At time $T$ we have $r_T\ge R_T-\delta$ by~\eqref{eq:terminal-data}. Thus
\begin{equation}\label{eq:initial-density}
 \begin{aligned}
  \norm{f_\delta(\cdot,0)}_{L^\infty(\HH)}
  &\le\Gamma\delta^{-2}\norm{\rho}_{L^\infty(\R^2)}
       \frac{R_0+h_\delta}{R_T-\delta}\\
  &=\Gamma\delta^{-2}\norm{\rho}_{L^\infty(\R^2)}G^{-1}(1+o(1)).
 \end{aligned}
\end{equation}
Extend $f_\delta(\cdot,0)$ by zero to $\R^2$. The maximum density enters~\eqref{eq:planar-upper} with exponent $1/2-1/p=\alpha/2$, so the factor $G^{-1}$ in~\eqref{eq:initial-density} yields
\begin{equation}\label{eq:initial-planar-upper}
 \norm{K*f_\delta(\cdot,0)}_{L^p(\R^2)}
 \le C_{p,\rho}\Gamma\delta^{-\alpha}G^{-\alpha/2}(1+o(1)).
\end{equation}

We now pass to the three-dimensional velocity. Let $D_0=B(X(0),R_0/4)\subset\HH$ and let $\Omega_0$ be its rotation about the symmetry axis. For small $\delta$ the core lies in $B(X(0),R_0/8)$. Since $3R_0/4\le r\le5R_0/4$ on $D_0$, Lemma~\ref{lem:kernel} and the cylindrical volume element give
\begin{align*}
 \norm{\BS(f_\delta(\cdot,0)e_\theta)}_{L^p(\Omega_0)}
 &\le (5\pi R_0/2)^{1/p}\norm{K*f_\delta(\cdot,0)}_{L^p(D_0)}
       +C\Gamma\ell_\delta\\
 &\le C_pR_0^{1/p}\norm{K*f_\delta(\cdot,0)}_{L^p(\R^2)}
       +C\Gamma\ell_\delta.
\end{align*}
Fix $R$ large enough that $\Omega_0\subset B_{R/2}(0)$. On $B_R(0)\setminus\Omega_0$ the distance from the core is at least $R_0/8$, so the core induces a velocity of size $O(\Gamma)$. Angular integration gives $\int_{\R^3}f_\delta(x,0)e_\theta\dd x=0$. Hence~\eqref{eq:farfield} bounds this velocity by $C\Gamma|x|^{-3}$ for $|x|\ge R$, and
\[
 \norm{\BS(f_\delta(\cdot,0)e_\theta)}_{L^p(\R^3\setminus B_R(0))}
 \le C\Gamma.
\]
Finally, \eqref{eq:reverse-localization} and the embedding $H^6(\R^3)\hookrightarrow L^p(\R^3)$ for $p>2$ give $\norm{u_\delta^{\mathrm b}(\cdot,0)}_{L^p(\R^3)}\le C$. Adding the background velocity, we obtain
\begin{equation}\label{eq:initial-total-upper}
 \begin{aligned}
  \norm{u_\delta(\cdot,0)}_{L^p(\R^3)}
  &\le C_{p,\rho}R_0^{1/p}\Gamma\delta^{-\alpha}G^{-\alpha/2}(1+o(1))\\
  &\quad+C\Gamma\ell_\delta+C.
 \end{aligned}
\end{equation}
The leading constant $C_{p,\rho}$ is independent of the background, $G$ and $T$. With these parameters fixed, the last two terms in~\eqref{eq:initial-total-upper} divided by $\Gamma\delta^{-\alpha}$ are $O(\delta^\alpha\ell_\delta+\delta^{\alpha/2})=o(1)$. Consequently,
\begin{equation}\label{eq:initial-limsup}
 \limsup_{\delta\to0}\frac{\norm{u_\delta(\cdot,0)}_{L^p(\R^3)}}{\Gamma\delta^{-\alpha}}
 \le C_{p,\rho}R_0^{1/p}G^{-\alpha/2}.
\end{equation}

\smallskip\noindent\textbf{Step 3. Lower bound for the final norm.}
Choose $\delta$ so small that $B(X(T),2\delta)$ meets neither the axis nor the background vorticity support at time $T$. For $\delta\le s\le2\delta$, let $C_s=\partial B(X(T),s)$, with unit tangent $\boldsymbol\tau$ and arc length measure $\dd\sigma(Y)$. By~\eqref{eq:terminal-data} every such circle encloses the entire core. Stokes' formula for the total velocity gives
\begin{equation}\label{eq:terminal-circulation}
 \begin{aligned}
 \left|\int_{C_s}(u_\delta^r,u_\delta^z)(Y,T)
                  \cdot\boldsymbol\tau(Y)\dd\sigma(Y)\right|
 &=\int_{B(X(T),s)}f_{\delta,T}(Y)\dd Y\\
 &=\Gamma.
 \end{aligned}
\end{equation}
Indeed, $\partial_ru_\delta^z-\partial_zu_\delta^r=f_{\delta,T}$ on the disk. The background velocity may be nonzero on $C_s$, but its circulation vanishes. H\"older's inequality now gives
\[
 \int_{C_s}|u_\delta(Y,T)|^p\dd\sigma(Y)
 \ge\Gamma^p(2\pi s)^{1-p}.
\]
Integrating over the meridional annulus and retaining the radial weight yields
\begin{align}
 \norm{u_\delta(\cdot,T)}_{L^p(\R^3)}^p
 &\ge2\pi(R_T-2\delta)
       \int_\delta^{2\delta}\int_{C_s}|u_\delta(Y,T)|^p\dd\sigma(Y)\dd s\notag\\
 &\ge(2\pi)^{2-p}(R_T-2\delta)\Gamma^p\delta^{2-p}
       \int_1^2 q^{1-p}\dd q.\label{eq:terminal-lower}
\end{align}
Therefore
\begin{equation}\label{eq:terminal-liminf}
 \begin{aligned}
  &\liminf_{\delta\to0}\frac{\norm{u_\delta(\cdot,T)}_{L^p(\R^3)}}{\Gamma\delta^{-\alpha}}
  \ge c_pR_T^{1/p},\\
  &c_p=\left((2\pi)^{2-p}\int_1^2q^{1-p}\dd q\right)^{1/p}>0.
 \end{aligned}
\end{equation}
The nonzero circulation in~\eqref{eq:terminal-circulation} and conservation of energy give $\norm{u_\delta(\cdot,0)}_{L^p}>0$. Comparing~\eqref{eq:terminal-liminf} with~\eqref{eq:initial-limsup}, we find
\[
 \liminf_{\delta\to0}\frac{\norm{u_\delta(\cdot,T)}_{L^p(\R^3)}}{\norm{u_\delta(\cdot,0)}_{L^p(\R^3)}}
 \ge c_{p,\rho}\left(\frac{R_T}{R_0}\right)^{1/p}G^{1/2-1/p}
 =c_{p,\rho}G^{1/2}.
\]
The factor $G^{1/p}$ comes from the cylindrical volume element and $G^{1/2-1/p}$ from~\eqref{eq:initial-density} and~\eqref{eq:planar-upper}. We can now choose $G$ arbitrarily large by Lemma~\ref{lem:background} and then take $\delta$ sufficiently small.
\end{proof}

\section{Velocity amplification for \texorpdfstring{$1<p<2$}{1 < p < 2}}\label{sec:low}
In this section we prove arbitrarily large $L^p$ amplification for $1<p<2$ by separating two vortex rings of opposite circulation. We choose their radii so close that their velocity fields nearly cancel at first. By time $4\pi$ the rings have moved apart, and this cancellation is lost.

\subsection{Continuity of circular-filament velocities}
In this subsection we justify the passage from thin rings to circular filaments in $L^p$ after normalizing each ring to have unit circulation. Let $v_Y=v_{R,Z}$ be the velocity induced by a circular filament of unit circulation, radius $R$ and height $Z$, where $Y=(R,Z)\in\HH$. By the Biot--Savart law,
\begin{equation}\label{eq:filament}
 v_{R,Z}(x)=\frac1{4\pi}\int_0^{2\pi}
 \frac{R e_\theta(\theta)\times[x-(R\cos\theta,R\sin\theta,Z)]}
 {|x-(R\cos\theta,R\sin\theta,Z)|^3}\dd\theta.
\end{equation}
The following lemma establishes the $L^p$ continuity of this velocity with respect to the radius and height of the circle.

\begin{lemma}\label{lem:filament}
For $1<p<2$, $v_{R,Z}\in L^p(\R^3)$ and
\begin{equation}\label{eq:filscale}
 \begin{aligned}
 v_{R,Z}(x)&=R^{-1}v_{1,0}((x-Ze_z)/R),\\
 \norm{v_{R,Z}}_{L^p(\R^3)}&=R^{3/p-1}\norm{v_{1,0}}_{L^p(\R^3)}.
 \end{aligned}
\end{equation}
The map $(R,Z)\mapsto v_{R,Z}$ is continuous from $(0,\infty)\times\R$ into $L^p(\R^3)$.
\end{lemma}
\begin{proof}
By scaling and translation in~\eqref{eq:filament} it suffices to consider the unit circle at height zero. By rotation we may take $x=(r,0,z)$. Its distance $s$ to the circle satisfies $s^2=(r-1)^2+z^2$. For $0<s<1/2$,
\[
 |v_{1,0}(x)|\le C\int_{-\pi}^{\pi}
 \frac{\dd\theta}{s^2+2r(1-\cos\theta)}
 \le C\int_{-\pi}^{\pi}\frac{\dd\theta}{s^2+\theta^2}\le\frac Cs .
\]
At infinity the term of order $|x|^{-2}$ vanishes since $\int_0^{2\pi}e_\theta(\theta)\dd\theta=0$, so $v_{1,0}(x)=O(|x|^{-3})$. Using polar coordinates in the cross section near the circle and spherical coordinates at infinity, we obtain
\[
 \norm{v_{1,0}}_{L^p}^p\le C_p\left(1+\int_0^{1/2}s^{1-p}\dd s
                    +\int_2^\infty s^{2-3p}\dd s\right)<\infty .
\]
Now~\eqref{eq:filscale} follows from~\eqref{eq:filament}, and translations and dilations are strongly continuous in $L^p$.
\end{proof}

Integrating first in the angular variable gives
\[
 \BS(fe_\theta)=\int_\HH v_Y f(Y)\dd Y,\qquad f\in C_c^\infty(\HH).
\]
The next lemma allows us to pass from concentration of the vorticity in the meridional plane to strong $L^p$ convergence of the velocity in $\R^3$.

\begin{lemma}\label{lem:stronglp}
Let $\mu_j$ be probability measures supported in $[a,b]\times\R$, $0<a\le b<\infty$. Suppose that for some $Y_*\in\HH$ we have $\mu_j(\HH\setminus B(Y_*,\eta))\to0$ for every $\eta>0$. Then for $1<p<2$,
\[
 \int_\HH v_Y\dd\mu_j(Y)\longrightarrow v_{Y_*}\quad\text{strongly in }L^p(\R^3).
\]
\end{lemma}
\begin{proof}
By~\eqref{eq:filscale}, $\norm{v_Y}_{L^p}$ is uniformly bounded on the strip, independently of the height. Hence Minkowski's inequality gives
\[
 \left\|\int_\HH v_Y\dd\mu_j(Y)-v_{Y_*}\right\|_{L^p}
 \le\sup_{|Y-Y_*|<\eta}\norm{v_Y-v_{Y_*}}_{L^p}
      +C\mu_j(\HH\setminus B(Y_*,\eta)).
\]
Let $j\to\infty$ and then $\eta\downarrow0$, using Lemma~\ref{lem:filament}.
\end{proof}

\subsection{Separation of two rings of opposite circulation}
We now prove Proposition~\ref{prop:low} by comparing the combined velocity field of the two rings at times $0$ and $4\pi$. To apply Lemma~\ref{lem:ring-concentration}, we keep the two radii distinct and fixed as the core radius tends to zero.

\begin{proposition}\label{prop:low}
For every $1<p<2$ and $\Lambda>1$ there exists a global smooth axisymmetric Euler solution $u$ without swirl, of finite energy and with compactly supported initial vorticity, such that
\[
 0<\norm{u(\cdot,0)}_{L^p(\R^3)},\qquad
 \norm{u(\cdot,4\pi)}_{L^p(\R^3)}>\Lambda\norm{u(\cdot,0)}_{L^p(\R^3)}.
\]
\end{proposition}
\begin{proof}
Set $T=4\pi$, $R_\pm=1\pm h$ and $\Gamma_\delta=|\log\delta|^{-1}$, where $0<h<1/4$ and $0<\delta<h/4$. With the profile $\rho$ of Section~\ref{sec:coupling}, take
\begin{equation}\label{eq:twoinit}
 \begin{aligned}
 \omega_{\delta,h}^{\pm}(Y,0)
   &=\pm\Gamma_\delta\delta^{-2}
     \rho\left(\frac{Y-(R_\pm,0)}{\delta}\right),\\
 \omega_{\delta,h}(Y,0)
   &=\omega_{\delta,h}^+(Y,0)+\omega_{\delta,h}^-(Y,0).
 \end{aligned}
\end{equation}
The two components have disjoint supports and circulations $\pm\Gamma_\delta$. Let $u_{\delta,h}$ be the global smooth Euler flow given by Lemma~\ref{lem:global-axisymmetric} with initial velocity $\BS(\omega_{\delta,h}(\cdot,0)e_\theta)$.

Since $R_->h$ and $R_+-R_-=2h$, Lemma~\ref{lem:ring-concentration} applies with $a_\pm=\pm1$, $D=h/2$ and $M=\norm{\rho}_\infty$. Transporting the two components by $u_{\delta,h}$ gives the probability measures $\pm\Gamma_\delta^{-1}\omega_{\delta,h}^\pm(Y,t)\dd Y$ by~\eqref{eq:transport}. For fixed $h$ and $t\in[0,T]$,~\eqref{eq:ring-concentration}--\eqref{eq:ring-radial-support} give concentration at $X_\pm(t)=(R_\pm,\pm t/(4\pi R_\pm))$ as $\delta\to0$ and confine both supports to $1/2\le r\le3/2$ for small $\delta$. Lemma~\ref{lem:stronglp} now gives
\begin{equation}\label{eq:twoconv}
 \Gamma_\delta^{-1}u_{\delta,h}(\cdot,t)
 \longrightarrow v_h(\cdot,t):=v_{X_+(t)}-v_{X_-(t)}
 \quad\text{in }L^p(\R^3).
\end{equation}
At $t=0$ the two heights coincide, whereas at $T=4\pi$ they are $\pm1/R_\pm$. By Lemma~\ref{lem:filament}, as $h\downarrow0$,
\[
 v_h(\cdot,0)\longrightarrow0,\qquad
 v_h(\cdot,T)\longrightarrow v_{1,1}-v_{1,-1}\ne0
 \quad\text{in }L^p(\R^3).
\]
Indeed, both fields are smooth near $(0,0,1)$, where~\eqref{eq:filament} gives the distinct values $e_z/2$ and $e_z/(2\cdot5^{3/2})$, respectively.

Choose $h$ so that $\norm{v_h(\cdot,T)}_{L^p}>\Lambda\norm{v_h(\cdot,0)}_{L^p}$. With $h$ fixed,~\eqref{eq:twoconv} gives the same inequality for $u_{\delta,h}$ for all sufficiently small $\delta$. The initial velocity is nonzero since the two vorticities in~\eqref{eq:twoinit} have disjoint supports.
\end{proof}

\section{Completion of the proof}\label{sec:completion}
In this section we prove Theorems~\ref{thm:euler} and~\ref{thm:ns}. The Euler flows constructed in Sections~\ref{sec:above} and~\ref{sec:low} give an arbitrarily large ratio of the final to the initial $L^p$ norm. We must now choose a smooth, compactly supported initial velocity with $L^p$ norm less than $\varepsilon$ so that the norm exceeds $M$ before time $\tau$. For Euler, a cutoff argument and scaling suffice. For Navier--Stokes, we first show that the amplification persists for small viscosity and then rescale to unit viscosity. In Section~\ref{sec:energy} we examine how small the initial kinetic energy can be in Theorem~\ref{thm:ns}.

\subsection{Compact approximation and the Euler theorem}\label{sec:compact}
To prove Theorem~\ref{thm:euler}, we first need to pass from compactly supported vorticity, as in Propositions~\ref{prop:high} and~\ref{prop:low}, to compactly supported velocity at time zero. The next lemma shows that we can cut off a vector potential of the initial velocity without losing the strict amplification inequality.

\begin{lemma}\label{lem:compact}
Let $u$ be a global smooth axisymmetric Euler solution without swirl, with pressure $\pi$ and finite energy. Suppose that its initial vorticity is smooth and compactly supported. Fix $T<\infty$. There are smooth, compactly supported, divergence-free initial velocities $u_{0,L}$, axisymmetric without swirl, whose global smooth Euler solutions $u_L$ satisfy, for each $1<p<\infty$,
\[
 \sup_{0\le t\le T}\norm{u_L(\cdot,t)-u(\cdot,t)}_{L^p(\R^3)}\longrightarrow0\quad(L\to\infty).
\]
In particular, any strict amplification inequality persists for sufficiently large $L$.
\end{lemma}
\begin{proof}
Let $\chi$ be a smooth radial function equal to one on $B_1$ and zero outside $B_2$, and put $\chi_L(x)=\chi(x/L)$. Since $\diver(\chi_L u_0)=\nabla\chi_L\cdot u_0$ for $u_0=u(\cdot,0)$, we cut off the vector potential $\boldsymbol{A}_0$ given by
\[
 \boldsymbol{\omega}_0=\curl u_0,\qquad
 \boldsymbol{A}_0=(-\Delta)^{-1}\boldsymbol{\omega}_0,\qquad
 \curl\boldsymbol{A}_0=u_0.
\]
Set
\[
 u_{0,L}=\curl(\chi_L\boldsymbol{A}_0)
 =\chi_Lu_0+\nabla\chi_L\times\boldsymbol{A}_0.
\]
This field is smooth, compactly supported and divergence free. At $(r,0,z)$, $r>0$, the first component of $\boldsymbol{A}_0$ vanishes by oddness in the source angle, and the third vanishes since $\boldsymbol{\omega}_0$ is azimuthal. By rotation, $\boldsymbol{A}_0$ is purely azimuthal. Hence $u_{0,L}$ is axisymmetric without swirl.

Since $\int_{\R^3}\boldsymbol{\omega}_0\,\dd x=0$, subtracting the Newton kernel at $x$ in the formula for $\boldsymbol{A}_0$ gives $|\nabla^k\boldsymbol{A}_0(x)|\le C_k|x|^{-2-k}$ for large $|x|$. By~\eqref{eq:farfield} and the product rule, $|\nabla^k(u_{0,L}-u_0)|$ is $O(L^{-3-k})$ on $L\le|x|\le 2L$ and $O(|x|^{-3-k})$ outside $B_{2L}$. Thus, for every integer $k\ge0$ and $1<p<\infty$,
\[
 \norm{\nabla^k(u_{0,L}-u_0)}_{L^p(\R^3)}
 \le C_{k,p,u_0}L^{3/p-3-k}.
\]
Taking $p=2$ and summing over $0\le k\le s$ gives convergence in $H^s$ for each integer $s\ge0$.

Lemma~\ref{lem:global-axisymmetric} gives a global smooth Euler solution $u_L$ without swirl. Set $w_L=u_L-u$. The standard commutator and product estimates give
\[
 \frac{\dd}{\dd t}\norm{w_L}_{H^3}
 \le C\bigl(\norm{u}_{H^4}+\norm{w_L}_{H^3}\bigr)\norm{w_L}_{H^3}.
\]
If $\sup_{0\le s\le t}\norm{w_L(s)}_{H^3}\le1$ for some $t\le T$, Gronwall's inequality gives
\[
 \norm{w_L(t)}_{H^3}\le C_{u,T}\norm{u_{0,L}-u_0}_{H^3}.
\]
For large $L$ the right-hand side is less than $1/2$, so the bound holds throughout $[0,T]$. In particular, $w_L\to0$ in $C([0,T];H^3)$, which proves the assertion for $2\le p<\infty$.

For $1<p<2$, let $q=2p/(2-p)$, so that $1/p=1/q+1/2$. For $v\in H^3$, write $w=v-u$ and $B(v,u)=v\cdot\nabla w+w\cdot\nabla u$. Since $q>2$, H\"older's inequality and Sobolev embedding give
\begin{equation}\label{eq:lowp-product}
 \begin{aligned}
 \norm{B(v,u)}_{L^p}
 &\le \norm{v}_{L^q}\norm{\nabla w}_{L^2}
       +\norm{w}_{L^2}\norm{\nabla u}_{L^q}\\
 &\le C_p\bigl(\norm{v}_{H^3}+\norm{u}_{H^3}\bigr)\norm{w}_{H^3}.
 \end{aligned}
\end{equation}
Applying the Helmholtz--Leray projection $\mathbb P$ to the difference of the Euler equations and integrating in $L^2$, we obtain
\[
 w_L(t)=u_{0,L}-u_0-\int_0^t\mathbb P B(u_L(s),u(s))\,\dd s .
\]
By~\eqref{eq:lowp-product} and the boundedness of $\mathbb P$ on $L^p$, the integrand belongs to $C([0,T];L^p)$. Thus the identity gives $w_L\in C([0,T];L^p)$ and
\[
 \sup_{0\le t\le T}\norm{w_L(t)}_{L^p}
 \le \norm{u_{0,L}-u_0}_{L^p}
     +C_{u,T,p}T\sup_{0\le t\le T}\norm{w_L(t)}_{H^3}
 \longrightarrow0 .
\]
Here the constant is uniform for large $L$ by the $H^3$ bound on $u_L$.
\end{proof}

Combining Lemma~\ref{lem:compact} with Propositions~\ref{prop:high} and~\ref{prop:low} gives arbitrarily large amplification for compactly supported initial velocities in both ranges of $p$.

\begin{corollary}\label{cor:compact-amplification}
For every $1<p<\infty$, $p\ne2$, and $\Lambda>1$, there are a finite $T>0$ and a global smooth axisymmetric Euler solution without swirl $u$, with divergence-free $u(\cdot,0)\in C_c^\infty(\R^3;\R^3)$, such that
\[
 \norm{u(\cdot,T)}_{L^p(\R^3)}>\Lambda\norm{u(\cdot,0)}_{L^p(\R^3)}>0.
\]
For every nonnegative integer $m$ and every $1<q<\infty$, it is continuous with values in $H^m(\R^3)\cap W^{m,q}(\R^3)$ on every finite time interval.
\end{corollary}
\begin{proof}
For $p>2$ choose the trajectory in Lemma~\ref{lem:background} so that $c_{p,\rho}G^{1/2}>4\Lambda$. Proposition~\ref{prop:high} then gives a ratio greater than $2\Lambda$ for all sufficiently small $\delta$, by~\eqref{eq:gain}. For $1<p<2$ apply Proposition~\ref{prop:low} with $2\Lambda$. In either case the initial norm is positive. Lemma~\ref{lem:compact} gives convergence of both endpoint norms, so the ratio exceeds $\Lambda$ for large $L$. Smoothness and compact support of the vorticity on finite intervals, together with~\eqref{eq:farfield}, give the asserted regularity.
\end{proof}

\begin{proof}[Proof of Theorem~\ref{thm:euler}]
For given $\varepsilon,\tau,M>0$, use Corollary~\ref{cor:compact-amplification} with $\Lambda>\max\{1,2M/\varepsilon\}$. Put $N=\norm{u(\cdot,0)}_{L^p(\R^3)}$. Then $\norm{u(\cdot,T)}_{L^p(\R^3)}>(2M/\varepsilon)N>0$. For $a,\lambda>0$, the velocity and pressure
\[
 \begin{aligned}
 \widetilde u(x,t)&=au(\lambda x,a\lambda t),\\
 \widetilde\pi(x,t)&=a^2\pi(\lambda x,a\lambda t)
 \end{aligned}
\]
solve the Euler equations. Both endpoint norms acquire the factor $a\lambda^{-3/p}$. Choosing $a=(\varepsilon/(2N))\lambda^{3/p}$ fixes the initial norm and leaves $\lambda$ free. With $t_*=T/(a\lambda)$ we obtain
\[
 \begin{aligned}
 \norm{\widetilde u(\cdot,0)}_{L^p(\R^3)}&=\varepsilon/2,\\
 \norm{\widetilde u(\cdot,t_*)}_{L^p(\R^3)}&=\frac{\varepsilon}{2N}\norm{u(\cdot,T)}_{L^p(\R^3)}>M,\\
 t_*&=\frac{2NT}{\varepsilon}\lambda^{-(1+3/p)}.
 \end{aligned}
\]
Taking $\lambda$ large gives $0<t_*<\tau$. The scaling preserves compact support of the initial velocity, all symmetry properties and global smoothness.
\end{proof}

\subsection{Small viscosity and the Navier--Stokes theorem}\label{sec:viscosity}
In this subsection we prove Theorem~\ref{thm:ns}. We first show that, for the initial data in Corollary~\ref{cor:compact-amplification}, the Navier--Stokes solution remains close to the Euler solution in $L^p$ up to time $T$ if the viscosity is sufficiently small. Both integrability assumptions in the next lemma follow from the $W^{2,p}$ regularity in Corollary~\ref{cor:compact-amplification}.

\begin{lemma}\label{lem:viscous-lp}
Let $1<p<\infty$ and $T>0$. Let $u$, with pressure $\pi$, be a smooth divergence-free Euler solution on $\R^3\times[0,T]$, with $u(\cdot,0)\in C_c^\infty(\R^3;\R^3)$, such that $u\in C([0,T];H^m(\R^3))$ for every integer $m\ge0$ and
\[
 u\in C([0,T];L^p(\R^3)),\qquad
 \int_0^T\norm{\Delta u(\cdot,t)}_{L^p(\R^3)}\dd t<\infty.
\]
There are $\nu_0>0$ and $C_{u,T,p}<\infty$ such that, for $0<\nu\le\nu_0$, the Navier--Stokes solution $v^\nu$ of viscosity $\nu$ with initial value $u(\cdot,0)$ exists smoothly through $T$ and
\begin{equation}\label{eq:viscous-lp}
 \begin{aligned}
 &\sup_{0\le t\le T}\norm{v^\nu(\cdot,t)-u(\cdot,t)}_{H^3(\R^3)}\\
 &\quad+\sup_{0\le t\le T}\norm{v^\nu(\cdot,t)-u(\cdot,t)}_{L^p(\R^3)}
 \le C_{u,T,p}\nu.
 \end{aligned}
\end{equation}
The constants may depend on the fixed reference solution $u$.
\end{lemma}
\begin{proof}
Let $\pi^\nu$ be the pressure of $v^\nu$, and write $w=v^\nu-u$ and $q=\pi^\nu-\pi$. The difference satisfies
\begin{equation}\label{eq:viscous-difference}
 \begin{cases}
 \partial_tw-\nu\Delta w+v^\nu\cdot\nabla w
 +w\cdot\nabla u+\nabla q=\nu\Delta u,\\
 \diver w=0,\\
 w(\cdot,0)=0.
 \end{cases}
\end{equation}
We first use the $H^3$ estimate to continue $v^\nu$ through $T$. On its interval of smooth existence, incompressibility and the commutator estimates give
\[
 \begin{aligned}
 \frac12\frac{\dd}{\dd t}\norm{w}_{H^3(\R^3)}^2
 +\nu\norm{\nabla w}_{H^3(\R^3)}^2
 &\le C\norm{u}_{H^4(\R^3)}\norm{w}_{H^3(\R^3)}^2\\
 &+C\norm{w}_{H^3(\R^3)}^3+\nu\norm{u}_{H^5(\R^3)}\norm{w}_{H^3(\R^3)}.
 \end{aligned}
\]
While $\norm{w}_{H^3(\R^3)}\le1$, regularizing the norm at zero and applying Gronwall's inequality gives $\norm{w}_{H^3(\R^3)}\le C_{u,T}\nu$. Choose $\nu_0$ so that $C_{u,T}\nu_0<1/2$. Since $w(\cdot,0)=0$, the norm cannot reach one before $T$ on the existence interval. Thus $v^\nu=u+w$ stays bounded in $H^3(\R^3)$, and the $H^3$ continuation criterion gives existence through $T$. Higher Sobolev norms propagate by the differentiated equations. In particular, $H^3(\R^3)\hookrightarrow W^{1,\infty}(\R^3)$ gives
\begin{equation}\label{eq:lipschitz-uniform}
 \sup_{0<\nu\le\nu_0}\sup_{0\le t\le T}
 \bigl(\norm{v^\nu(t)}_{H^3}+\norm{v^\nu(t)}_{W^{1,\infty}}\bigr)
 \le C_{u,T}.
\end{equation}

For $2\le p<\infty$, Sobolev embedding gives~\eqref{eq:viscous-lp}. For $1<p<2$ the $H^3$ estimate alone does not give convergence in $L^p$, so we use~\eqref{eq:lowp-product} again. Applying $\mathbb P$ to~\eqref{eq:viscous-difference} and using $w(0)=0$ and $\diver\Delta u=0$, we obtain the Duhamel formula in $L^2$,
\[
 w(t)=\int_0^t e^{\nu(t-s)\Delta}
 \bigl[\nu\Delta u(s)-\mathbb P B(v^\nu(s),u(s))\bigr]\,\dd s .
\]
By~\eqref{eq:lowp-product}, \eqref{eq:lipschitz-uniform} and the boundedness of $\mathbb P$ on $L^p$, the projected nonlinear term is continuous in $L^p$ and its norm is bounded by $C_{u,T,p}\norm{w(s)}_{H^3}$ uniformly in $\nu$. Since $\Delta u\in L^1(0,T;L^p)$, strong continuity and contractivity of the heat semigroup on $L^p$ give $w\in C([0,T];L^p)$ and
\begin{equation}\label{eq:viscous-lowp-duhamel}
 \sup_{0\le t\le T}\norm{w(t)}_{L^p}
 \le C_{u,T,p}T\sup_{0\le t\le T}\norm{w(t)}_{H^3}
     +\nu\int_0^T\norm{\Delta u(s)}_{L^p}\,\dd s .
\end{equation}
The $H^3$ estimate and the assumed integrability of $\Delta u$ bound the right-hand side of~\eqref{eq:viscous-lowp-duhamel} by $C_{u,T,p}\nu$. This proves~\eqref{eq:viscous-lp}.
\end{proof}

The next proposition shows how to rescale this small-viscosity flow to obtain norm inflation at unit viscosity. It is here that we use $p<3$.

\begin{proposition}\label{prop:viscous-transfer}
Fix $1<p<3$. Suppose that, for every $\Lambda>1$, there are $T>0$ and a smooth Euler solution $u$ satisfying the hypotheses of Lemma~\ref{lem:viscous-lp}, with smooth compactly supported divergence-free initial velocity, such that
\[
 \norm{u(\cdot,T)}_{L^p(\R^3)}>\Lambda\norm{u(\cdot,0)}_{L^p(\R^3)}>0.
\]
Then for every $\varepsilon,\tau,M>0$ there is a classical solution $\widetilde u$ of the unforced unit-viscosity Navier--Stokes equations, with $\widetilde u(\cdot,0)\in C_c^\infty(\R^3;\R^3)$ divergence free, and $0<t_*<\tau$, such that
\[
 \norm{\widetilde u(\cdot,0)}_{L^p(\R^3)}<\varepsilon,\qquad
 \norm{\widetilde u(\cdot,t_*)}_{L^p(\R^3)}>M.
\]
\end{proposition}
\begin{proof}
Choose $\Lambda>\max\{1,2M/\varepsilon\}$ and fix the corresponding $u$ and $T$. Let $v^\nu$ be the solution of Lemma~\ref{lem:viscous-lp} and write $N=\norm{v^\nu(\cdot,0)}_{L^p}=\norm{u(\cdot,0)}_{L^p}>0$. By~\eqref{eq:viscous-lp},
\[
 \frac{\norm{v^\nu(\cdot,T)}_{L^p}}{N}
 \longrightarrow\frac{\norm{u(\cdot,T)}_{L^p}}{N}>\Lambda
 \qquad(\nu\downarrow0).
\]
Thus the ratio exceeds $\Lambda$ for all sufficiently small $\nu$.

The change $v^\nu(x,t)\mapsto a v^\nu(\lambda x,a\lambda t)$ gives viscosity $a\nu/\lambda$ and initial norm $a\lambda^{-3/p}N$. To make these equal to $1$ and $\varepsilon/2$, respectively, set $\gamma=3/p-1>0$ and take
\begin{equation}\label{eq:ns-rescaling}
 \begin{aligned}
 \lambda&=\left(\frac{2N}{\nu\varepsilon}\right)^{1/\gamma},\\
 a&=\lambda/\nu,\\
 \widetilde u(x,t)&=a v^\nu(\lambda x,a\lambda t).
 \end{aligned}
\end{equation}
Then $\widetilde u$ solves the unit-viscosity Navier--Stokes equations with pressure $a^2\pi^\nu(\lambda x,a\lambda t)$. At $t_*=\nu T/\lambda^2$ the amplification ratio is unchanged. Hence
\[
 \begin{aligned}
 \norm{\widetilde u(\cdot,0)}_{L^p}&=\varepsilon/2,\\
 \norm{\widetilde u(\cdot,t_*)}_{L^p}
 &=\frac{\varepsilon}{2}\frac{\norm{v^\nu(\cdot,T)}_{L^p}}{N}
 >\Lambda\varepsilon/2>M.
 \end{aligned}
\]
Since $N$ and $T$ are fixed,
\[
 t_*=T\nu^{1+2/\gamma}\left(\frac{\varepsilon}{2N}\right)^{2/\gamma}
 \longrightarrow0\quad(\nu\downarrow0).
\]
Taking $\nu$ small gives $0<t_*<\tau$. The scaling preserves smoothness, incompressibility and compact support of the initial velocity.
\end{proof}

\begin{proof}[Proof of Theorem~\ref{thm:ns}]
For $1<p<3$, $p\ne2$, apply Proposition~\ref{prop:viscous-transfer} to the Euler solutions of Corollary~\ref{cor:compact-amplification}. This gives the required growth on $[0,t_*]$.

The rescaled initial velocity $u_0$ is smooth, compactly supported and axisymmetric without swirl. Uniqueness preserves axisymmetry, and the azimuthal component satisfies a homogeneous equation with zero initial data. Smoothness at the axis gives $(\curl u_0)^\theta/r\in L^2(\R^3)\cap L^\infty(\R^3)$, so the global regularity theory for axisymmetric Navier--Stokes flows without swirl~\cite{UY68,GS15} applies. Classical uniqueness identifies the resulting global solution with the one constructed on $[0,t_*]$. Propagation of higher Sobolev regularity gives $u\in C([0,T];H^m(\R^3))$ for every finite $T$ and every nonnegative integer $m$.
\end{proof}

\subsection{Norm inflation and kinetic energy}\label{sec:energy}
We finally consider how small the initial kinetic energy can be in Theorem~\ref{thm:ns}. For $2<p<3$ the rescaling~\eqref{eq:ns-rescaling} allows us to make both the initial $L^p$ norm and the kinetic energy arbitrarily small. For $1<p<2$ we shall show that the initial energy must diverge along every sequence exhibiting norm inflation.

\begin{corollary}\label{cor:small-energy-inflation}
Let $2<p<3$. For every $\varepsilon,\tau,M>0$, there are a divergence-free axisymmetric velocity without swirl $u_0\in C_c^\infty(\R^3;\R^3)$ and a time $0<t_*<\tau$ such that its unique global smooth solution of the unforced unit-viscosity Navier--Stokes equations satisfies
\begin{equation}\label{eq:small-energy-inflation}
 \begin{aligned}
  \norm{u_0}_{L^p(\R^3)}+\norm{u_0}_{L^2(\R^3)}&<\varepsilon,\\
  \norm{u(\cdot,t_*)}_{L^p(\R^3)}&>M,\\
  \sup_{t\ge0}\norm{u(\cdot,t)}_{L^2(\R^3)}&<\varepsilon.
 \end{aligned}
\end{equation}
\end{corollary}
\begin{proof}
Use the axisymmetric Euler flow without swirl from the proof of Theorem~\ref{thm:ns}. Keep $u$ and $T$ fixed and write $N=\norm{u(\cdot,0)}_{L^p}$ and $E=\norm{u(\cdot,0)}_{L^2}$. The rescaling~\eqref{eq:ns-rescaling} gives
\begin{equation}\label{eq:small-energy-scaling}
 \begin{aligned}
  \norm{\widetilde u(\cdot,0)}_{L^2(\R^3)}
  &=\nu^{-1}\lambda^{-1/2}E\\
  &=E\left(\frac{\varepsilon}{2N}\right)^{\frac{p}{2(3-p)}}
       \nu^{\frac{3(p-2)}{2(3-p)}}\longrightarrow0.
 \end{aligned}
\end{equation}
The exponent of $\nu$ is positive since $2<p<3$. We can therefore take $\nu$ small enough that the conclusions of Proposition~\ref{prop:viscous-transfer} hold and $\norm{\widetilde u(\cdot,0)}_{L^2}<\varepsilon/2$. Since $\norm{\widetilde u(\cdot,0)}_{L^p}=\varepsilon/2$, the sum of the two initial norms is less than $\varepsilon$. The global solution of Theorem~\ref{thm:ns} satisfies
\[
 \norm{\widetilde u(\cdot,t)}_{L^2}^2
 +2\int_0^t\norm{\nabla\widetilde u(\cdot,s)}_{L^2}^2\dd s
 =\norm{\widetilde u(\cdot,0)}_{L^2}^2
 <\varepsilon^2/4,\qquad t\ge0.
\]
This proves~\eqref{eq:small-energy-inflation}.
\end{proof}

For $1<p<2$ the power of $\nu$ in~\eqref{eq:small-energy-scaling} is negative, so the initial energy of this family diverges as $\nu\downarrow0$. The following estimate shows that this is necessary for every such inflation sequence, even without symmetry assumptions.

\begin{proposition}\label{prop:energy-lowp}
Let $1<p<2$ and $T>0$. Let $u\in C([0,T];H^3(\R^3))$ be a classical solution of the unforced unit-viscosity Navier--Stokes equations, with initial velocity $u_0\in L^p(\R^3)$. Then $u\in C([0,T];L^p(\R^3))$ and
\begin{equation}\label{eq:energy-lowp}
 \norm{u(\cdot,t)}_{L^p(\R^3)}
 \le \norm{u_0}_{L^p(\R^3)}
 +C_p t^{1/p-1/2}\norm{u_0}_{L^2(\R^3)}^{2/p},
 \qquad 0\le t\le T,
\end{equation}
where $C_p$ depends only on $p$.
\end{proposition}
\begin{proof}
Put $E=\norm{u_0}_{L^2}$. The energy identity gives $\norm{u(\cdot,t)}_{L^2}\le E$. The Duhamel formula, initially interpreted in $L^2$, yields
\begin{equation}\label{eq:energy-duhamel}
 \begin{aligned}
  w(t)&=u(\cdot,t)-e^{t\Delta}u_0\\
      &=-\int_0^t e^{(t-s)\Delta}\mathbb P\diver(u\otimes u)(s)\dd s.
 \end{aligned}
\end{equation}
The energy bound gives $\norm{u(s)\otimes u(s)}_{L^1}\le E^2$. To use it in~\eqref{eq:energy-duhamel} we need the $L^1$ norm of the kernel of the full operator $e^{t\Delta}\mathbb P\diver$. If $G_t$ is the heat kernel, the Oseen kernel of $e^{t\Delta}\mathbb P$ is
\[
 \mathbf{G}_{ij}(t,x)
 =\delta_{ij}G_t(x)+\int_t^\infty\partial_i\partial_jG_s(x)\dd s.
\]
By heat kernel scaling,
\[
 \norm{\nabla\mathbf{G}(t,\cdot)}_{L^1}
 \le C\left(\norm{\nabla G_t}_{L^1}
       +\int_t^\infty\norm{\nabla^3G_s}_{L^1}\dd s\right)
 \le Ct^{-1/2}.
\]
It follows that the integral in~\eqref{eq:energy-duhamel} belongs to $L^1$ and satisfies
\[
 \norm{w(t)}_{L^1}\le C\int_0^t(t-s)^{-1/2}E^2\dd s
 \le C t^{1/2}E^2.
\]
The energy bound and the $L^2$ contractivity of the heat semigroup also give $\norm{w(t)}_{L^2}\le2E$. With $\theta=2/p-1\in(0,1)$, interpolation therefore gives
\[
 \norm{w(t)}_{L^p}
 \le\norm{w(t)}_{L^1}^{\theta}\norm{w(t)}_{L^2}^{1-\theta}
 \le C_p t^{\theta/2}E^{1+\theta}
 =C_p t^{1/p-1/2}E^{2/p}.
\]
Combining this estimate with the $L^p$ contractivity of $e^{t\Delta}$ proves~\eqref{eq:energy-lowp}.

For continuity, set $r=t-s$ in~\eqref{eq:energy-duhamel} and extend the integrand by zero for $r\ge t$. Its $L^1$ norm is bounded by $CE^2r^{-1/2}$ on $(0,T)$. Since $u\otimes u\in C([0,T];L^1)$, dominated convergence gives $w\in C([0,T];L^1)$. Interpolation with its $L^2$ continuity gives $w\in C([0,T];L^p)$. Strong continuity of the heat semigroup on $L^p$ completes the proof.
\end{proof}

\begin{remark}\label{rem:energy-distinction}
For $1<p<2$, Proposition~\ref{prop:energy-lowp} shows that any sequence of classical Navier--Stokes solutions with $t_n\to0$, $\norm{u_{0,n}}_{L^p}\to0$ and $\norm{u_n(\cdot,t_n)}_{L^p}\to\infty$ must satisfy $\norm{u_{0,n}}_{L^2}\to\infty$. For $2<p<3$, Corollary~\ref{cor:small-energy-inflation} realizes such norm inflation with $\norm{u_{0,n}}_{L^p}+\norm{u_{0,n}}_{L^2}\to0$ and with global smooth solutions. At $p=2$, the energy inequality rules out norm inflation.

Fix $1<p<3$, $p\ne2$, and $T>0$. In Theorem~\ref{thm:ns} take $\varepsilon=1/n$, $\tau=\min\{T,1/n\}$ and $M=n$. Then $u_{0,n}\to0$ in $L^p$ while $\norm{u_n}_{C([0,T];L^p)}\ge\norm{u_n(\cdot,t_n)}_{L^p}>n$ for some $0<t_n<\tau$. Hence no solution map agreeing with these global classical solutions can be continuous at zero from the $L^p$ topology to $C([0,T];L^p)$. For $2<p<3$, Corollary~\ref{cor:small-energy-inflation} gives the same conclusion with the $L^p\cap L^2$ topology on the initial data. The observation times vary with $n$.
\end{remark}

\section*{Declaration of AI use}
We used generative AI to draw both figures and to write up the standard cutoff argument in the proof of Lemma~\ref{lem:compact}. It also helped us polish the English and check the manuscript for errors.

\bibliographystyle{amsplain-fullauthors}
\bibliography{references}

\end{document}